\documentclass[11pt,a4paper,oneside]{amsart}
\usepackage{enumitem}
\usepackage{amssymb}
\usepackage{mathrsfs}
\usepackage{amsthm}
\usepackage{url}
\usepackage{float}
\usepackage{mathabx}
\usepackage[hidelinks]{hyperref}
\usepackage{tikz-cd}
\newcommand{\cv}{\mathcal {V}}
\newcommand{\gs}{\sigma}
\newcommand{\cp}{\mathcal {P}}
\newcommand{\flag}{\operatorname{Flag}}
\usepackage[capitalize]{cleveref} 
\usepackage{tikz-cd}
\usepackage{amscd}
\usepackage[a4paper, margin=1in]{geometry}

\makeatletter
\@namedef{subjclassname@1991}{Mathematical subject classification 1991}
\@namedef{subjclassname@2000}{Mathematical subject classification 2000}
\@namedef{subjclassname@2010}{Mathematical subject classification 2010}
\@namedef{subjclassname@2020}{Mathematical subject classification 2020}
\makeatother
\newtheorem{theorem}{Theorem}[section]
\newtheorem{lemma}[theorem]{Lemma}
\newtheorem{corollary}[theorem]{Corollary}
\newtheorem{proposition}[theorem]{Proposition}
\newtheorem{problem}[theorem]{Problem}
\newtheorem{def_prop}[theorem]{Definition--Proposition}
\theoremstyle{definition}
\newtheorem{definition}[theorem]{Definition}
\newtheorem{remark}[theorem]{Remark}
\newtheorem{example}[theorem]{Example}

\theoremstyle{plain}
\usepackage{thmtools}

\newcommand{\ch}{\mathcal {H}}

\newcommand{\FP}{\mathsf{FP}}
\newcommand{\F}{\mathsf{F}}

\newcommand{\poset}{\mathsf{P}}

\newcommand{\Z}{\mathbb{Z}}

\newcommand{\RR}{\mathbb{R}}

\newcommand{\onto}{\twoheadrightarrow}

\usepackage{tikz}
\usetikzlibrary{arrows,quotes}

\def\raag{right-angled Artin group }

\newcommand{\lb}{b^{(2)}}

\DeclareMathOperator{\thi}{th}

\makeatletter
\DeclareFontFamily{OMX}{MnSymbolE}{}
\DeclareSymbolFont{MnLargeSymbols}{OMX}{MnSymbolE}{m}{n}
\SetSymbolFont{MnLargeSymbols}{bold}{OMX}{MnSymbolE}{b}{n}
\DeclareFontShape{OMX}{MnSymbolE}{m}{n}{
    <-6>  MnSymbolE5
   <6-7>  MnSymbolE6
   <7-8>  MnSymbolE7
   <8-9>  MnSymbolE8
   <9-10> MnSymbolE9
  <10-12> MnSymbolE10
  <12->   MnSymbolE12
}{}
\DeclareFontShape{OMX}{MnSymbolE}{b}{n}{
    <-6>  MnSymbolE-Bold5
   <6-7>  MnSymbolE-Bold6
   <7-8>  MnSymbolE-Bold7
   <8-9>  MnSymbolE-Bold8
   <9-10> MnSymbolE-Bold9
  <10-12> MnSymbolE-Bold10
  <12->   MnSymbolE-Bold12
}{}

\let\llangle\@undefined
\let\rrangle\@undefined
\DeclareMathDelimiter{\llangle}{\mathopen}%
                     {MnLargeSymbols}{'164}{MnLargeSymbols}{'164}
\DeclareMathDelimiter{\rrangle}{\mathclose}%
                     {MnLargeSymbols}{'171}{MnLargeSymbols}{'171}
\makeatother

\begin{document}

\title{Thurston Norm for Graphs of Free Abelian Groups and RAAGs}

\author{Bora Olmez}
\address{Department of Pure Mathematics \& Mathematical Statistics, University of Cambridge, Cambridge, UK}
\email{bo301@cam.ac.uk}

\maketitle  

\begin{abstract}
Let $G \not\cong \mathbb{Z}$ be the fundamental group of a finite graph of free abelian groups of finite, non-zero rank. We show that the splitting complexity along an epimorphism $\phi:G\to \mathbb{Z}$ equals $-\chi^{(2)}(\ker\ \phi)$ thus defining a Thurston-type seminorm $\vert \vert \cdot \vert \vert : H^1(G;\mathbb{R}) \to \mathbb{R}$ which measures the splitting complexity of integral characters. This extends the work of Kudlinska for one-ended, coherent RAAGs to this larger class of groups. 

We then turn to twisted $L^2$-Betti numbers of RAAGs which we compute under mild assumptions; the main tool to this end is the polytopes of Jaikin-Zapirain, Kudlinska, S\'anchez-Peralta and the Mayer-Vietoris type spectral sequence of Davis and Okun. 
\end{abstract}

\setcounter{tocdepth}{1}
\tableofcontents

\section{Introduction}
Let $M$ be a compact, connected, orientable $3$-manifold and $0 \neq \phi \in H^1(M;\mathbb{Z})$. Consider \[\vert \vert \phi \vert \vert_T:= \min\{\chi_{-}(S): S\subseteq M \text{ is a properly embedded surface dual to } \phi\}\]
 where the \textit{complexity} $\chi_{-}(S)$ of a surface $S$ with connected components $S_1,S_2, \cdots, S_n$, is \[\chi_{-}(S):=\sum_{i=1}^{n}\max\{-\chi(S_i),0\}.\]

 In his seminal paper \cite{Thurston1986}, Thurston shows that $||\cdot||: H^1(M;\mathbb{Z}) \to \mathbb{R}_{\geq 0}$ can be extended continuously to a function on $H^1(M;\mathbb{R})$ that is convex and linear on rays through the origin, called the \textit{Thurston seminorm} on $M$. The \textit{Thurston norm ball}  \[B_T := \{\phi \in H^1(M;\mathbb{R}): \vert \vert \phi \vert \vert_T \leq 1 \}\] is a finite-sided rational polyhedron which is a polytope precisely when $\vert \vert \cdot \vert \vert_T$ is a norm. Thurston shows in \cite{Thurston1986} that a primitive integral class $\phi$ of positive Thurston seminorm is induced by a fibration $M \to S^1$ with connected fibre if and only if $\phi/ \vert \vert \phi \vert \vert _T$ lies in the relative interior of one of the distinguished collection of facets of $B_T$, called the \textit{fibred facets}. 

 If $M$ is irreducible, Stallings' fibering theorem \cite{stallings1962fibering} identifies this condition with finite generation of the kernel of the corresponding epimorphism $\phi: \pi_1(M) \twoheadrightarrow \mathbb{Z}$. This provides one motivation for studying Thurston-type invariants for groups.

 A group-theoretic analogue of the \textit{splitting complexity} of integral characters of a group was proposed in \cite{FriedlLuckTillmann2019}. This was subsequently adapted by Kudlinska in \cite{kudlinska2026thurstonnormcoherentrightangled} focusing on the class of coherent, one-ended right-angled Artin groups (RAAGs). We give an outline of this definition (see Definition \ref{def:complexity_of_Gtree} for the precise formulation). If $G$ is a group and $\phi \in H^1(G;\mathbb{Z})$ a non-trivial character, then a graph-of-groups splitting of $G$ is said to be \textit{dual} to $\phi$ if every vertex group is identified with a subgroup of $\ker \phi$. The \textit{complexity} of a single-vertex graph-of-groups splitting is then the sum $\sum_{e \in E^+(X)}-|\phi(t_e)|\chi(\mathbb{X}_e)$ where $t_e$ is the stable letter associated to edge $e \in E^+(X)$. The \textit{splitting complexity} $c(G;\phi)$ of $G$ along $\phi$ is defined to be the infimal complexity over all single-vertex graph-of-groups splittings dual to $\phi$ with vertex and edge groups of type $\FP$.  \\

We focus on fundamental groups of graphs of free abelian groups of finite, nonzero rank. We show that with the above notion of \textit{splitting complexity}, this class of groups admits a Thurston-type norm analogous to the Thurston norm for 3-manifolds.

\begin{restatable}{theorem}{mainthm} \label{thm_main}
Let $G \not\cong \mathbb{Z}$ be the fundamental group of a finite graph of free abelian groups of finite non-zero rank. There is a canonical continuous function 
    \[ \| \cdot \|_T \colon H^1(G; \RR) \to \RR \]
    which satisfies the following properties.
    \begin{enumerate}
        \item The function $\| \cdot \|_T$ is convex and linear on rays through the origin.
        \item For any non-trivial integral character $\phi \in H^1(G ; \Z)$, we have that $\| \phi \|_T = c(G; \phi)$ where $c(G; \phi)$ is the \emph{splitting complexity} of $\phi$.
        \item In particular, for any \textit{algebraically fibred} epimorphism $\phi \colon G \to \Z$, i.e. such that $\ker \phi$ is finitely generated, we have that $\| \phi \|_T = -\chi(\ker \phi)$, where $\chi(\ker \phi)$ is the Euler characteristic of $\ker \phi$.
    \end{enumerate}
\end{restatable}

Thus, the splitting complexity on nonzero integral characters extends to a seminorm on $H^1(G;\mathbb{R})$. In particular, this class of groups has the property described in \cite[Problem 1.4]{kudlinska2026thurstonnormcoherentrightangled}. 

The key result that allows us to prove Theorem \ref{thm_main} relates the splitting complexity to $L^2$-Euler characteristic. 

\begin{restatable}{proposition}{mainprop}\label{thm:general case}
    Let $G=\pi_1(\mathbb{X},\mathcal{T}) \not\cong\mathbb{Z}$ where $\mathbb{X}$ is a finite graph of free abelian groups (of finite, non-zero rank). Suppose $\phi \colon G \onto \Z$ is an epimorphism. Then the $L^2$-Euler characteristic of the kernel of $\phi$ satisfies
\[-\chi^{(2)}(\ker \phi)= b_1^{(2)}(\ker \phi)=c(G; \phi).\]

\end{restatable}

This extends Kudlinska's identification of splitting complexity with $-\chi^{(2)}(\ker \phi)$ for one-ended, coherent, right-angled Artin groups \cite{kudlinska2026thurstonnormcoherentrightangled}. A conclusion similar to that of Proposition \ref{thm:general case} is also reached in \cite[Corollary 1.5]{jaikinzapirain2026thurstonnormpolytopessplitting} using different methods. For a torsion-free virtually (finitely generated free)-by-cyclic
group $G$ and an epimorphism $\phi\colon G\onto\Z$, they show
that \[
b_1^{(2)}(\ker\phi)
=
\min\left\{
    b_1^{(2)}(H)
    \;\middle|\;
    \begin{array}{l}
      G=K\ast_{H,\theta}\text{ is an HNN splitting dual to }\phi,\\
      K\text{ and }H\text{ are finitely generated}
    \end{array}
\right\}.
\] In our setting, the local edge cost
is likewise $-\chi(H)=b_1^{(2)}(H)$, but the minimisation is over
finite-type single-vertex splittings and each edge contribution
is weighted by the absolute value of $\phi$ on its stable letter.

\medskip 
A crucial tool in proving Theorem \ref{thm_main} and Proposition \ref{thm:general case} is $L^2$-invariants of finite graphs of (non-trivial, finite rank) free abelian groups studied in Section \ref{l2inv}. In this section, the universal $L^2$-torsion of fundamental groups of finite graphs of non-trivial finite rank free abelian groups is also calculated, which may be of independent interest. We compute the $L^2$-polytope from the infinite cyclic vertex and edge groups, and show that when $G \not\cong \mathbb{Z}$, it is represented by a single polytope. The thickness of the $L^2$-polytope defines the seminorm which we show agrees with the $L^2$-Euler characteristic. The construction of the minimal complexity single-vertex graph-of-groups splitting of finite type dual to a given character is carried out using a local procedure leveraging the results in \cite{Cashen_2016} on BNS invariants. 

\medskip Theorem \ref{thm_main} was proven in \cite{kudlinska2026thurstonnormcoherentrightangled} for the special case of one-ended, coherent RAAGs; these admit graphs-of-groups splittings with finite, non-zero rank free abelian edge and vertex groups such that the underlying graph is a tree and the vertex groups have rank at least $2$. 

To prove the result for a one-ended, coherent RAAG, $A_L$, Kudlinska \cite[Proposition 4.12]{kudlinska2026thurstonnormcoherentrightangled} shows that for an epimorphism $\phi:A_L \twoheadrightarrow \mathbb{Z}$ and $k \geq 0$, 
\begin{equation} \label{formula} b_k^{(2)}(\ker \phi) = \sum_{v \in V(L)} \vert \phi(v) \vert \tilde{b}_{k-1}(\operatorname{Lk}_L(v)). \end{equation} Kudlinska asked whether the same formula holds under the weaker assumption that $A_L$ is $L^2$-acyclic \cite[Question 4.13]{kudlinska2026thurstonnormcoherentrightangled}. Some work in this direction had been done previously in \cite{FisherHughesLeary2024}, where Fisher, Hughes and Leary proved the formula with restrictions on the finiteness properties of the kernel. Specifically, it is shown in  \cite[Theorem~3.12(2)]{FisherHughesLeary2024} that if $A_L$ is a RAAG and $\phi: A_L \twoheadrightarrow \mathbb{Z}$ is an epimorphism such that $\ker \phi$ is of type $\FP_{p+1}(\mathbb{Q})$, then the formula (\ref{formula}) holds for all $0 \leq k \leq p$.

\begin{remark}
    Theorem 3.12 in \cite{FisherHughesLeary2024} claims the above under the hypothesis that $\ker \phi$ is of type $\FP_{p}(\mathbb{Q})$. However, Example \ref{FHL counter} is a counterexample in this generality.
\end{remark}

Note that if $\ker \phi$ is of type $\FP_{p+1}(\mathbb{Q})$, we have that $b_k^{(2)}(K)<\infty$ for $0 \leq k \leq p+1$ and the exact sequence \[1 \to \ker \phi\to A_L \to \mathbb{Z} \to 1\] along with \cite[Theorem 7.2,(5)]{Luck2013} gives that $b_k^{(2)}(A_L)=0$ for $0 \leq k \leq p+1$. We show this assumption on the right-angled Artin group suffices to prove the same formula (\ref{formula}) for the \textit{twisted-$L^2$-Betti numbers}, $b_k^{(2)}(\ker \phi)$, as above. This therefore generalises \cite[Theorem 3.12]{FisherHughesLeary2024} and answers \cite[Question 4.13]{kudlinska2026thurstonnormcoherentrightangled} in the positive.  
\begin{theorem} \label{l2 betti}
 Let $A_L$ be a right-angled Artin group determined by flag complex $L$ such that $b_k^{(2)}(A_L)=b_{k+1}^{(2)}(A_L)=0$ for some $k \geq 0$ and $\phi: A_L \to \mathbb{Z}$ an epimorphism. Then \[b_k^{(2)}(\ker \phi) = \sum_{v \in V(L)} |\phi(v)|\tilde{b}_{k-1}(\operatorname{Lk}_L(v))\] 
\end{theorem}

We will give explicit examples  in Section \ref{explicit examples} which demonstrate that there are cases covered by Theorem \ref{l2 betti} which are not covered by \cite[Theorem 3.12]{FisherHughesLeary2024}. Moreover, we will demonstrate that Theorem \ref{l2 betti} is best possible in a precise sense.

\medskip 

The twisted $L^2$-Betti numbers are intimately related to the  \textit{Thurston map} defined by Jaikin-Zapirain, Kudlinska, S\'anchez-Peralta and its higher $L^2$-Betti number analogues \cite{jaikinzapirain2026thurstonnormpolytopessplitting}. Specifically, Theorem \ref{l2 betti} will be proven on the way of computing the polytope $P_k$ constructed in \cite{jaikinzapirain2026thurstonnormpolytopessplitting} for RAAGs under the additional hypothesis that the $(k+1)$-th $L^2$-Betti number of the RAAG vanishes (see Section \ref{comp betti} for the definition of the polytopes). We achieve this by using the Mayer-Vietoris type spectral sequence of \cite{davis2010cohomologycomputationsartingroups} which is also employed in \cite{FisherHughesLeary2024}. 

\begin{theorem} \label{JZKSP polytopes}
    Let $G$ be a RAAG associated to flag complex $L$ with $b_k^{(2)}(G)=b_{k+1}^{(2)}(G)=0$.  Define $\mathcal{D}$ to be the Linnell Ring of $G$, $U = [G,G]$, $\mathcal{D}_U$ the division closure of $\mathbb{Q}U$ in $\mathcal{D}$, and $S$ the subring of $\mathcal{D}$ generated by $\mathcal{D}_U$ and $G$. Set $N_k = H_k(G;S)$. Then, 
 \[[N_k]=\sum_{v \in V(L)} \tilde{b}_{k-1}(\operatorname{Lk}_L(v))[S/S(g_v-1)]\] in $K_0(\mathcal{T}_S)$. Therefore \[P_k=P(N_k) = \sum_{v \in V(L)} \tilde{b}_{k-1}(\operatorname{Lk}_L(v))[0,\pi(g_v)]\] in $\mathfrak{P}_T(G_{\text{fab}})$. 
\end{theorem}

In particular, $P_k$ is a zonotope, that is, a Minkowski sum of line segments and thus Theorem \ref{JZKSP polytopes} gives a positive answer to \cite[Problem 3]{jaikinzapirain2026thurstonnormpolytopessplitting} in this setting. This, however, is not the full picture; the following is not known. 

\begin{problem}
    Let $G=A_L$ be a RAAG associated to a flag complex $L$ with $b_k^{(2)}(G) = 0$. Compute the polytope $P_k$ in $\mathfrak{P}_T(G_{\operatorname{fab}})$ without assuming that $b_{k+1}^{(2)}(G)=0$.
\end{problem}

\noindent \textbf{Acknowledgements.} The author is deeply grateful to Monika Kudlinska for her invaluable mentorship and guidance throughout this project. The author was supported by the University of Cambridge Summer Research in Mathematics Bursary and the London Mathematical Society Undergraduate Research Bursary URB-2026-51. \\

\noindent \textbf{AI Declaration:} Chat GPT 6.2 Sol was used for the purpose of proofreading this manuscript.

\section{Preliminaries}

\subsection{Ring theory}

Every ring in this article is assumed to be associative and unital.

\begin{definition}[Ore condition] \label{definition_Ore}
    Let $R$ be a ring and $S \subseteq R$ a multiplicative subset. The ring $R$ satisfies the \emph{right Ore condition for $S$} if for any $r \in R$ and $s \in S$ there exists some $u \in R$ and $v \in S$ such that $rv = su$. The subset $S$ is \emph{right reversible} if whenever $sr =0$ for some $r \in R, s \in S$, then $rv=0$ for some $v \in S$. A ring $R$ is a \emph{right Ore domain} if $R$ is a domain and satisfies the right Ore condition with respect to $R - \{0\}$.
\end{definition}

Suppose that $R$ satisfies the right Ore condition with respect to $S$ and that $S$ is right reversible. We define an equivalence relation $\sim$ on the Cartesian product $R \times S$ so that $(r,s) \sim (r',s')$ if and only if there exist elements $t, t' \in R$ such that $rt = r't'$ and $st = s't' \in S$. The \emph{Ore localisation of $R$ with respect to $S$} is the set of equivalence classes \[\mathrm{Ore}(R,S) := \left.(R \times S) \middle/ \sim \right. .\]
When $R$ is an Ore domain and $S = R - \{0\}$, we simply write \[\mathrm{Ore}(R) := \mathrm{Ore}(R, R - \{0\}) .\]

\begin{definition}
    A ring $R$ is a \emph{division ring} if for any $r \in R - \{0\}$ there exists $s \in R$ such that $sr = 1$ and $rs = 1$. Note that if such an element $s$ exists then it is unique. We call such $s$ the \emph{inverse} of $r$ and denote it by the symbol $r^{-1}$.
\end{definition}

If $R$ is a division ring and $S$ is a subset of $R$, then we define the \emph{division closure} of $S$ in $R$, denoted by $\bar{S}$, to be the intersection of all division closed subrings of $R$ that contain $S$. 

\begin{lemma}\label{lemma:oreDomainSkew}
    If $R$ is an Ore domain then the Ore localisation $\mathrm{Ore}(R)$ is a division ring.
\end{lemma}



Let $\pi \colon G \twoheadrightarrow H$ be a group epimorphism with kernel $K$. Fix a set-theoretic section $s \colon H \to G$ of $\pi$. Let $\Z K \ast H$ be the set of all finite linear combinations $\sum_{h\in H} \lambda_h\ \ast h$ of elements in $H$ with coefficients in the group ring $\Z K$.

We define a ring structure on the set $\Z K \ast H$, as follows. 
Addition is defined to be pointwise. Multiplication in $\Z K \ast H$ is defined by linearly extending the operation 
\[ (\lambda_g \ast g) \cdot (\lambda_h \ast h) := \lambda_g \mathrm{c}_{s(g)}(\lambda_h) s(g) s(h) s(gh)^{-1} \ast gh,\]
where for any $x \in G$, \[\mathrm{c}_x \colon \Z K \to \Z K\]
is the function defined by linearly extending the conjugation action by $x$ on $K$, $k \mapsto x k x^{-1}$ for all $k \in K$.

 We write $\Z K \ast_s H$ to denote the resulting ring. 

\begin{lemma}\label{lemma:twisted_group_ring}
    The twisted group ring $\Z K \ast_s H$ is isomorphic to the (untwisted) group ring $\Z G$ via the map $\Z G \to \Z K \ast_s H$ defined by linearly extending
    \[ g \mapsto g \cdot ((s \circ \pi ) (g))^{-1} \ast \pi(g). \]
\end{lemma}

Let $R$ be a ring and let $\alpha \in \operatorname{Aut}(R)$. The \emph{skew Laurent polynomial ring} $R[t^{\pm 1};\alpha]$ consists of finite sums $\sum_{n \in \mathbb{Z}} r_nt^n$ with $r_n \in R$ such that addition is coefficientwise and multiplication is determined by \[
    (r t^m)\cdot (r' t^n)=r\alpha^m(r')t^{m+n}
    \qquad (r,r'\in R, m,n\in\mathbb Z).
\]

In particular, $tr=\alpha(r)t$ so that this is the twisted group ring $R * \mathbb{Z}$ in which $m \in \mathbb{Z}$ acts on $R$ by $\alpha^m$ with the basis element $\overline{m}$ corresponding to $t^m$. 
\subsection{Bass--Serre theory}

A \emph{(combinatorial) graph} $X$ consists of a vertex set $V(X)$,
a directed edge set $E(X)$, a fixed-point-free involution
$e \mapsto \bar e$ on $E(X)$, and initial and terminal vertex maps
\[
\iota,\tau \colon E(X) \to V(X)
\]
such that $\iota(\bar e)=\tau(e)$ for every $e\in E(X)$.
An \emph{orientation} of $X$ is a subset $E^+(X)\subseteq E(X)$
containing exactly one edge from each pair $\{e,\bar e\}$.

A \emph{graph of groups}
$\mathbb{X}=(X,\mathbb{X}_{\bullet},\iota_{\bullet})$
consists of a connected graph $X$, a vertex group $\mathbb{X}_v$
for each $v\in V(X)$, an edge group $\mathbb{X}_e$ for each
$e\in E(X)$ with $\mathbb{X}_e=\mathbb{X}_{\bar e}$, and a
monomorphism
\[\iota_e\colon \mathbb{X}_e\hookrightarrow\mathbb{X}_{\tau(e)}\]
for each $e\in E(X)$.

Let $F(E(X))$ be the free group on $E(X)$ and set
\[F_{\mathbb{X}}=\left(\bigast_{v\in V(X)}\mathbb{X}_v\right)*F(E(X)).\]
For a spanning tree $\mathcal{T}$ of $X$, the \emph{fundamental group}
of $\mathbb{X}$ with respect to $\mathcal{T}$ is the quotient
$\pi_1(\mathbb{X},\mathcal{T})=F_{\mathbb{X}}/N_{\mathcal{T}}$,
where $N_{\mathcal{T}}$ is the normal closure in $F_{\mathbb{X}}$ of
\[\{e\bar e\mid e\in E(X)\} \cup \{e\iota_e(a)e^{-1}\iota_{\bar e}(a)^{-1} \mid e\in E(X),\ a\in\mathbb{X}_e\} \cup \{e\mid e\in E(\mathcal{T})\}. \]
The isomorphism type of
$\pi_1(\mathbb{X},\mathcal{T})$ is independent of $\mathcal{T}$,
and we write $\pi_1(\mathbb{X})$ when the choice of spanning tree
is immaterial. We say that $G$ admits a \emph{graph-of-groups splitting}
$\mathbb{X}$ if $G\cong\pi_1(\mathbb{X},\mathcal{T})$ for some
spanning tree $\mathcal{T}$ of $X$.

A \emph{$G$-tree} is a simplicial tree $T$ equipped with an action of
    $G$ by graph automorphisms \textit{without inversions} meaning that for every $g\in G$
and $e\in E(T)$, we have $g\cdot e\neq\bar e$.

Let $T$ be a $G$-tree. The \emph{quotient graph of groups}
$\mathbb{X}_T$ has underlying graph $X=G\backslash T$. Choose a
spanning tree $\mathcal{T}$ of $X$ and a subtree
$\hat{\mathcal{T}}$ of $T$ that projects isomorphically onto
$\mathcal{T}$. We call $\hat{\mathcal{T}}$ a \emph{tree of
representatives}. The vertex groups are the stabilisers of the
corresponding vertices of $\hat{\mathcal{T}}$. For edges in
$\mathcal{T}$, the edge groups are the stabilisers of the
corresponding edges of $\hat{\mathcal{T}}$, and the edge
inclusion maps are induced by subgroup inclusion.

For each edge outside $\mathcal{T}$, choose one of its two
directions, say $e$, and a lift $\hat e$ whose initial vertex
lies in $\hat{\mathcal{T}}$. The edge group is the stabiliser
of $\hat e$. Choose an element $t_e\in G$ taking the chosen
representative of the terminal vertex of $e$ to the terminal
vertex of $\hat e$. The edge inclusion maps are again induced
by subgroup inclusion: at the initial vertex this is the
inclusion into the chosen vertex group, while at the terminal
vertex we follow inclusion by conjugation by $t_e^{-1}$.
For the reverse direction, set $t_{\bar e}=t_e^{-1}$.

The inclusions of the vertex groups in $G$, together with the
assignment sending each non-tree edge generator $e$ to $t_e$
and each tree-edge generator to the identity, induce a
homomorphism  \[\Phi:\pi_1(\mathbb{X}_T,\mathcal{T})\to G.\]
The fundamental theorem of Bass--Serre theory states that $\Phi$ is an isomorphism. Conversely, any graph-of-groups
splitting $G\cong\pi_1(\mathbb{X},\mathcal{T})$ gives rise to a
$G$-tree, called the \emph{Bass--Serre tree} of the splitting,
whose quotient graph of groups is isomorphic to $\mathbb{X}$.
See \cite{Serre2003} for details.
\subsection{Finiteness properties}

Let $G$ be a group and $R$ a ring. We say that $G$ is of \emph{type $\FP$ over $R$}, denoted by $\FP (R)$, if the trivial $RG$-module $R$ admits a finite-length resolution by finitely generated projective $RG$-modules. Similarly, a group is of type $\FP_n(R)$ if $R$ admits a projective resolution whose modules in degrees $0,\cdots,n$ are finitely generated. A group is of \emph{type $\FP$} if it is of type $\FP(\Z)$. A group is of type $\F$ if it has a finite classifying space. 

\subsection{BNS-invariants} 
In \cite{Bieri1987}, the \textit{Bieri-Neumann-Strebel (BNS) invariant} $\Sigma(G)$ of a finitely generated group $G$ was defined.  We will follow the conventions in \cite{Cashen_2016} in defining it and presenting some of its properties. Let $G$ be a finitely generated group and $S(G)$ be the sphere of projective classes of non-zero homomorphisms $\phi \in H^1(G;\mathbb{R})$. In particular, if we write $[\phi]$ for the class of $\phi$, then $[\phi]=[\psi]$ iff there exists $\lambda > 0$ such that $\phi = \lambda \psi$. 

For a subgroup $H \leq G$, let $S(G,H):=\{[\phi] \in S(G) : H \leq \ker \phi\}$ with the complement of this subsphere in $S(G)$ denoted by $S(G,H)^c$. If $\iota_{H}:H \hookrightarrow G$ denotes the inclusion map, we write $\iota_{H}^{*}:S(G,H)^c \to S(H)$ for the restriction map $[\phi] \mapsto [\phi \vert_{H}]$. \\

Let $\operatorname{Cay}(G;\mathcal{G})$ be the Cayley graph of $G$ with respect to a finite generating set $\mathcal{G}$ with vertex set identified with $G$. For $\phi:G \to \mathbb{R}$, let $\operatorname{Cay}(G;\mathbb{G})^{[0,\infty)}$ denote the induced subgraph of $\operatorname{Cay}(G;\mathcal{G})$ consisting of the vertices in $\phi^{-1}([0,\infty])$. One of the ways to define the BNS invariant $\Sigma(G)$ is the following.  
\begin{def_prop}
The \textit{BNS invariant} $\Sigma(G)$ of a finitely generated group $G$ is such that $[\phi] \in S(G)$ is in $\Sigma(G)$ if and only if $\operatorname{Cay}(G;\mathcal{G})^{[0,\infty)}$ is connected for some, equivalently, for every generating set $\mathcal{G}$ of $G$.  
\end{def_prop}

\begin{theorem}[Bieri--Neumann--Strebel {\cite{Bieri1987}}]
\label{classification of fg}
    Let $N$ be a normal subgroup of $G$ with $G/N$ abelian. Then $N$ is finitely generated if and only if $S(G,N) \subseteq \Sigma(G)$
\end{theorem}
Applying Theorem \ref{classification of fg} to the case $N=\ker \phi$, where $\phi: G \to \mathbb{Z}$ is a non-trivial homomorphism, $S(G,N)=\{[\phi],[-\phi]\}$ so $\ker \phi$ is finitely generated if and only if $[\phi],[-\phi] \in \Sigma(G)$.

Let $\varsigma$ be the class of all finitely generated groups $H$ such that $\Sigma(H)=S(H)$. The following corollary from \cite{Cashen_2016} will be used to construct the minimal complexity splitting for the class of groups consisting of those that are not ascending HNN-extensions. 

Recall that a graph of groups is reduced if, given an edge $e$ with distinct endpoints $v_1,v_2$, the inclusions $\mathbb{X}_e \hookrightarrow \mathbb{X}_i$ are proper. 
\begin{corollary}[Cashen--Levitt {\cite[Corollary~2.10]{Cashen_2016}}] \label{BNS}
Let $G$ be the fundamental group of a finite reduced graph of groups $G$, with every vertex group in $\varsigma$. 
 Assume that $G$ is not an ascending HNN-extension. Then  $[\varphi]\in \Sigma(G)$ if and only if    $\varphi $ is non-trivial on every edge group. \end{corollary}

The following lemma, again from \cite{Cashen_2016}, will deal with the case of ascending HNN-extensions. 
\begin{lemma}[Cashen--Levitt {\cite[Lemma~2.1(2)]{Cashen_2016}}]\label{ascending HNN}
Let $G$ be an HNN-extension $\langle G_1,t \mid t^{-1}at =
  \sigma(a)\text{ for } a\in A\rangle$ with finitely generated base group $G_1$, 
subgroup $A \leq G_1$, and injection $\sigma:  A \hookrightarrow G_1$. Then:
\[S(G,A)^c\cap (\iota_{G_1}^*)^{-1}(\Sigma(G_1))\subset \Sigma(G).\]\label{item:HNN}
\end{lemma}
\subsection{$L^2$-Betti numbers}
Let $L^2(G)$ denote the Hilbert space of square-summable formal
sums over $G$ with coefficients in $\mathbb{C}$:
\[L^2(G) = \left\{\sum_{g\in G}\lambda_g g \;\middle|\; \lambda_g\in\mathbb{C},\
\sum_{g\in G}|\lambda_g|^2<\infty \right\}.
\]
The \emph{group von Neumann algebra} $\mathcal{N}(G)$ of $G$ is the algebra of bounded operators on $L^2(G)$ that commute with the right regular action of $G$. The left regular action gives an embedding $\mathbb{Z}G\hookrightarrow\mathcal{N}(G)$, making $\mathcal{N}(G)$ an $\mathcal{N}(G)$-$\mathbb{Z}G$-bimodule.

Let $X$ be a $G$-CW complex, and let $C_{\bullet}(X)$ be its cellular chain complex of left $\Z G$-modules. The $k$-th $L^2$-homology of $X$ is
\[H_k^{(2)}(X;G):=H_k\bigl(\mathcal{N}(G)\otimes_{\Z G} C_{\bullet}(X)\bigr).\]
The $k$-th $L^2$-Betti number of $X$ is
\[b_k^{(2)}(X;G):=\dim_{\mathcal{N}(G)} H_k^{(2)}(X;G)\in [0,\infty], \] where $\dim_{\mathcal{N}(G)}$ denotes the \emph{extended von Neumann dimension} in the sense of L\"{u}ck \cite[Definition~6.20]{Lueck2002}.

The $k$-th $L^2$-Betti number of $G$ is
\[b_k^{(2)}(G):=b_k^{(2)}(\widetilde{X};G),\] where $\widetilde{X}$ is the universal cover of a classifying space $X$ for $G$. We say that $G$ is \emph{$L^2$-acyclic} if $b_k^{(2)}(G)=0$ for all $k\geq 0$.

\medskip

A group $G$ is \emph{$L^2$-finite} if
\[ \sum_{k\geq 0} b_k^{(2)}(G)<\infty.\]
For an $L^2$-finite group $G$, the \emph{$L^2$-Euler characteristic} is defined by \[\chi^{(2)}(G):=\sum_{k\geq 0}(-1)^k b_k^{(2)}(G).\]

\begin{lemma}[{\cite[Theorem~1.35(2)]{Lueck2002}}] \label{lemma:type_F_euler}
If $G$ is of type $\F$, then $G$ is $L^2$-finite and $\chi^{(2)}(G)=\chi(G)$.
\end{lemma}

\subsubsection{The Atiyah conjecture}
The embedding $\mathbb{Z}G\hookrightarrow\mathcal{N}(G)$ extends to an embedding $\mathbb{Q}G\hookrightarrow\mathcal{N}(G)$. Let $S$ be the set of non-zero-divisors in $\mathcal{N}(G)$. By \cite[Theorem~8.22]{Lueck2002}, the Ore localisation $\mathrm{Ore}(\mathcal{N}(G),S)$ exists. The \emph{Linnell ring} $\mathcal{D}_G$ is the division closure of $\mathbb{Q}G$ in this localisation.

\begin{definition}[{\cite{Linnell1993}}] \label{thm:Atiyah}
We say that a torsion-free group $G$ satisfies the \emph{Atiyah conjecture over $\mathbb{Q}$} if $\mathcal{D}_G$ is a division ring.
\end{definition}

\begin{theorem}[{L\"{u}ck \cite[Lemma~10.28(3)]{Lueck2002}}]\label{lueck}
Let $G$ be a torsion-free group satisfying the Atiyah conjecture over $\mathbb{Q}$. Then, for every $k\geq 0$,
\[b_k^{(2)}(G) = \dim_{\mathcal{D}_G} H_k(G;\mathcal{D}_G).\]
\end{theorem}

\section{Polytopes}

\subsection{The polytope group}

Let $H$ be a free abelian group of finite rank, and regard $H$ as
a lattice in $V:=H\otimes_{\Z}\RR$ via the natural inclusion.
A \emph{polytope} in $V$ is the convex hull of a non-empty finite
set of points. It is \emph{integral} if all its vertices lie in $H$.

For polytopes $P,Q\subseteq V$, their \emph{Minkowski sum} is
\[
P+Q:=\{p+q\mid p\in P,\ q\in Q\}.
\]
The integral polytopes form an abelian monoid under Minkowski
addition, with identity $\{0\}$. Its Grothendieck group
$\mathfrak{P}(H)$ is called the \emph{polytope group} of $H$.
We write $P-Q$ for the class of a pair $(P,Q)$. Thus
$P_1-Q_1=P_2-Q_2$ if and only if $P_1+Q_2=P_2+Q_1$, and
addition is given by taking Minkowski sums in each coordinate.
We call an element of $\mathfrak{P}(H)$ a \emph{single polytope}
if it can be written as $P-\{0\}$ for an integral polytope $P$.

Let $\mathfrak{C}(H)$ be the subgroup of $\mathfrak{P}(H)$
consisting of differences of singleton polytopes. The
\emph{translation-invariant polytope group} is
\[
\mathfrak{P}_T(H):=\mathfrak{P}(H)/\mathfrak{C}(H).
\]
We call an element of $\mathfrak{P}_T(H)$ a \emph{single polytope}
if it is the image of a single polytope in $\mathfrak{P}(H)$.

For a finitely generated group $G$, write
$\mathfrak{P}_T(G):=\mathfrak{P}_T(G_{\mathrm{fab}})$, where
$G_{\mathrm{fab}}$ is the free abelianisation of $G$. A homomorphism $\psi\colon G_1\to G_2$ induces a homomorphism
$(G_1)_{\mathrm{fab}}\to (G_2)_{\mathrm{fab}}$, which extends
linearly to a map
$(G_1)_{\mathrm{fab}}\otimes_{\Z}\RR \longrightarrow (G_2)_{\mathrm{fab}}\otimes_{\Z}\RR$. 
Taking images of polytopes under this linear map induces a
homomorphism $\psi_*\colon\mathfrak{P}_T(G_1)\to\mathfrak{P}_T(G_2)$.
In this way, $\mathfrak{P}_T$ defines a covariant functor from
finitely generated groups to abelian groups.

For a polytope $P\subseteq V$ and a linear map
$\phi\colon V\to\RR$, the \emph{thickness of $P$ along $\phi$} is
\[\thi_P(\phi):=\max_{p\in P}\phi(p)-\min_{p\in P}\phi(p).\]
Thickness is additive under Minkowski sums and vanishes on
singletons. Thus, for each fixed $\phi$, it defines a homomorphism
$\thi_\bullet(\phi)\colon\mathfrak{P}_T(H)\to\RR$. Explicitly, if
$\mathcal{P}$ is represented by $P-Q$, then
\[
\thi_{\mathcal{P}}(\phi):=\thi_P(\phi)-\thi_Q(\phi).
\]
\begin{lemma}\label{lemma:polytope_seminorm}
If $\mathcal{P}\in\mathfrak{P}_T(H)$ is a single polytope, then
$\thi_{\mathcal{P}}$ is a seminorm on $\mathrm{Hom}(H,\RR)$.
\end{lemma}

\subsection{The polytope homomorphism}

Let $H$ and $V$ be as above, and let $RH$ be a possibly twisted
group ring. A non-zero element $x\in RH$ is a finite sum
$x=\sum_{h\in H}x_hh$ with coefficients in $R$. Its
\emph{Newton polytope} is the convex hull of its support:
\[
\mathcal{P}(x):=\operatorname{conv}\{h\in H\mid x_h\neq 0\}
\subseteq V.
\]

Assume that $RH$ is an Ore domain and write $\mathrm{Ore}(RH)$ for its Ore division ring of fractions \cite[Corollary~1.3.3]{Cohn1977}. Every non-zero element of $\mathrm{Ore}(RH)$ can be written as $xy^{-1}$ with $x,y\in RH\setminus\{0\}$. We set
\[\mathcal{P}(xy^{-1}):=\mathcal{P}(x)-\mathcal{P}(y)\in\mathfrak{P}(H).\]

\begin{lemma}[{\cite[Lemma~3.12]{Kielak2020}}]
\label{lemma_polytope_hom}
The class $\mathcal{P}(xy^{-1})$ is independent of the chosen
fraction representation, and the resulting map induces a
homomorphism
\[\mathcal{P}\colon \mathrm{Ore}(RH)^\times_{\mathrm{ab}}\longrightarrow \mathfrak{P}(H).\]
\end{lemma}

Composing $\mathcal{P}$ with the quotient map to
$\mathfrak{P}_T(H)$ gives a homomorphism 
\[\mathcal{P}_T\colon\mathrm{Ore}(RH)^\times_{\mathrm{ab}}\longrightarrow \mathfrak{P}_T(H).\]
Since the Newton polytope of a non-zero monomial is a singleton,
$\mathcal{P}_T$ kills the classes of monomials. We refer to both
$\mathcal{P}$ and $\mathcal{P}_T$ as \emph{polytope homomorphisms}.
\subsection{Universal $L^2$-torsion}

For a group $G$, let $K_1^w(\Z G)$ denote the weak $K_1$-group
of Friedl and L\"uck \cite{FriedlLueck2017}. Suppose that $G$ is torsion-free and satisfies the Atiyah
conjecture. By \cref{thm:Atiyah}, the Linnell ring $\mathcal D_G$
is a division ring. In this case, the weak $K_1$-group
$K_1^w(\Z G)$ is generated by classes $[f]$ of endomorphisms
$f\colon(\Z G)^k\to(\Z G)^k$ of free left $\Z G$-modules for which
\[
\mathrm{id}_{\mathcal D_G}\otimes_{\Z G} f
\colon
\mathcal D_G\otimes_{\Z G}(\Z G)^k
\longrightarrow
\mathcal D_G\otimes_{\Z G}(\Z G)^k
\]
is an isomorphism. The defining relations are additivity under
composition and additivity for block upper-triangular
endomorphisms with respect to their diagonal blocks. Extension
of scalars preserves these relations and hence induces a
homomorphism
\[
\theta\colon K_1^w(\Z G)\longrightarrow K_1(\mathcal D_G),
\qquad
[f]\longmapsto
[\mathrm{id}_{\mathcal D_G}\otimes_{\Z G} f].
\]

The \emph{weak Whitehead group} $\operatorname{Wh}^w(G)$ is the
quotient of $K_1^w(\Z G)$ by the subgroup generated by the classes
$[\pm g]$, where $\pm g$ acts on $\Z G$ by right multiplication.

For a finite free $L^2$-acyclic $G$-CW complex $X$, Friedl and
L\"uck define the \emph{universal $L^2$-torsion}
$\rho_u^{(2)}(X)\in\operatorname{Wh}^w(G)$ from the based cellular
chain complex of $X$ \cite{FriedlLueck2017}. The class in
$\operatorname{Wh}^w(G)$ is independent of the choices of
oriented lifts of the cells of $G\backslash X$.

\begin{remark}\label{trivial whitehead}
If $G$ is $L^2$-acyclic, of type $\F$, and has trivial Whitehead
group, then $\rho_u^{(2)}(X)$ is independent of the choice of
finite free model $X$ for $EG$
\cite[Theorem~2.5(1)]{FriedlLueck2017}. We denote this class by
$\rho_u^{(2)}(G)$.
\end{remark}
\subsection{The $L^2$-polytope}

Let $G$ be a finitely generated group. Let $G_{\mathrm{fab}}$ denote the free abelianisation of $G$ and let $K$ be the kernel of the natural quotient map $\pi \colon G \twoheadrightarrow G_{\mathrm{fab}}$. Fix a set-theoretic section $s \colon G_{\mathrm{fab}} \to G$ of $\pi$.  By \cref{lemma:twisted_group_ring}, there exists an isomorphism between the group ring $\Z G$ and the twisted group ring $\Z K \ast_s G_{\mathrm{fab}}$.

Suppose moreover that $G$ is torsion-free and satisfies the Atiyah conjecture. Then, every automorphism of $K \trianglelefteq G$ extends to an automorphism of $\mathcal{D}_K$, and the embedding $( \mathbb{Z}K \hookrightarrow \mathcal{D}_K) \otimes_{K} \mathbb{Z}G$ gives rise to the twisted group ring $\mathcal{D}_K \ast_s G_{\mathrm{fab}}.$ 

Since $G_{\mathrm{fab}}$ is free abelian of finite rank and $K$ is torsion free and satisfies the Atiyah conjecture, by \cite[Theorem~10.38, Lemma~10.69]{Lueck2002} the twisted group ring $\mathcal{D}_K \ast_s G_{\mathrm{fab}}$ is an Ore domain, and the inclusion $\mathcal{D}_K \ast_s G_{\mathrm{fab}} \hookrightarrow \mathcal{D}_G$ induces an isomorphism
\[ F \colon \mathrm{Ore}(\mathcal{D}_K \ast_s G_{\mathrm{fab}}) \to \mathcal{D}_G.\]

\noindent This gives a homomorphism \[
\begin{split}
K_1^w(\mathbb ZG)
&\xrightarrow{\theta}
K_1(\mathcal D_G)
\xrightarrow{\det_{\mathcal D_G}}
\mathcal D_G^\times/
[\mathcal D_G^\times,\mathcal D_G^\times] \\
&\xrightarrow{(F^{-1})_*}
\operatorname{Ore}(\mathcal D_K*_sG_{\mathrm{fab}})^\times_{\mathrm{ab}}
\xrightarrow{\mathcal P_T}
\mathfrak P_T(G_{\mathrm{fab}})
\end{split}
\] which descends to a homomorphism \[\mathbb{P}:\operatorname{Wh}^w(G) \to \mathfrak{P}_T(G_{\text{fab}})\] 
\medskip

\begin{definition}[The $L^2$-polytope] \label{definition:l2_polytope}
    Let $G$ be a group of type $\F$ which satisfies the Atiyah conjecture. Let $Y$ be a finite $L^2$-acyclic $K(G,1)$-complex with universal cover $X$. The $L^2$-polytope of $X$ is defined by $\mathcal{P}(X;G):=\mathbb{P}(-\rho_u^{(2)}(X)) \in \mathfrak{P}_T(G_{\text{fab}})$. 
\end{definition}

\medskip

\begin{theorem}[{Kielak \cite[Theorem~5.17]{Kielak2020}}]
    Let $G$ be an $L^2$-acyclic group of type $\F$ which satisfies the Atiyah conjecture. Suppose that $Y_1$ and $Y_2$ are finite $K(G,1)$-complexes. Then, 
\[\mathcal{P}(\widetilde{Y}_1; G) = \mathcal{P}(\widetilde{Y}_2; G).\]    
\end{theorem}

Hence, we may write $\mathcal{P}(G)$ to denote the $L^2$-polytope $\mathcal{P}(\tilde{Y}; G)$ for any $K(G,1)$-complex $Y$.

\medskip

\begin{example} \label{ex_torsion_abelian}
By \cite[Example 2.3]{FriedlLueck2017}, the universal $L^2$-torsion of the infinite cyclic group $G=\left\langle z \right\rangle$ is given by  \[\rho_u^{(2)}(G)=[z-1] \in \operatorname{Wh}^w(G).\]  

For all $k \geq 2$, $\rho_u^{(2)}(\mathbb{Z}^k) = 0$ in $\operatorname{Wh}^w(\mathbb{Z}^n)$ as  \[\rho_u^{(2)}(\mathbb{R}^k;\mathbb{Z}^k) = \chi(\mathbb{R}^{k-1}/\mathbb{Z}^{k-1}) \cdot \rho_u^{(2)}(\mathbb{R};\mathbb{Z})=0\] for $k \geq 2$ by the product formula in \cite[Theorem 3.5(5)]{FriedlLueck2017}. Thus the $L^2$-polytope $\mathcal{P}(\mathbb{Z})$ is represented by $-[0,1]$ and the $L^2$-polytope of the free abelian group of rank $k \geq 2$ is trivial. \end{example}

The following lemma will be our main tool for calculating $L^2$-torsion.

\begin{lemma} \label{lemma_sum_polytopes}
Let $G_1,G_2,H$ be $L^2$-acyclic groups of type $\F$ such that $\operatorname{Wh}(H)$,  $\operatorname{Wh}(G_1)$, $\operatorname{Wh}(G_2)$ are all trivial. Then $\rho_u^{(2)}(\bullet)$ is well-defined for all these groups by Remark \ref{trivial whitehead} and the following hold: 
\begin{enumerate}

    \item Suppose that $G \cong G_1 * _{H} G_2$ and $\operatorname{Wh}(G)=0$. Let $\iota_i:G_i \hookrightarrow G, \iota_H: H \hookrightarrow G$ be the natural inclusions. Then $G$ is of type $\F$, $L^2$-acyclic, and its universal $L^2$-torsion is well-defined, and given by \[\rho_u^{(2)}(G)=(\iota_1)_{\star} \rho_u^{(2)}(G_1)+(\iota_2)_{\star}\rho_u^{(2)}(G_2)-(\iota_H)_{\star}\rho_u^{(2)}(H)\] in $\operatorname{Wh}^w(G)$. 
    \item Suppose that $G \cong G_1 * _{H}$ is an HNN extension and $\operatorname{Wh}(G)=0$. Let $\iota_1:G_1 \hookrightarrow G, \iota_H: H \hookrightarrow G$ be the natural inclusions. Then $G$ is of type $\F$, $L^2$-acyclic, and its universal $L^2$-torsion is well-defined, and given by \[\rho_u^{(2)}(G)=(\iota_1)_{\star} \rho_u^{(2)}(G_1)-(\iota_H)_{\star}\rho_u^{(2)}(H)\] in $\operatorname{Wh}^w(G)$. 
\end{enumerate}
\end{lemma}
\begin{proof} 
The amalgamated-product case follows from 
\cite[Theorem 2.11(2)]{FriedlLueck2017}. For the HNN extension case, let $\alpha,\beta:H \hookrightarrow G_1$ be the associated monomorphisms. Choose $X_1 \simeq BG_1, Y \simeq BH$ to be finite CW-complexes such that $f_{\alpha},f_{\beta}:Y \to X_1$ are cellular maps which induce $\alpha,\beta$, respectively. Then the graph of spaces \[X :=\left(X_1 \sqcup (Y \times [0,1]) \right)/((y,0) \sim f_{\alpha}(y), (y,1) \sim f_{\beta}(y))\] is a finite classifying space for $G$. Its universal cover is a tree of contractible edge and vertex spaces. Thus, $G$ is of type $\F$. 

By pulling back the pushout 
\[
\begin{tikzcd}[column sep=huge, row sep=large]
Y\times\{0,1\}
  \arrow[r, hook, shorten >=-2pt]
  \arrow[dd, to path={(\tikztostart) -- ([xshift=-5pt]\tikztotarget)\tikztonodes},
    "{\scriptstyle f_\alpha\sqcup f_\beta}"']
&
Y\times[0,1]
  \arrow[dd, shorten >=-2pt]
\\
\\
X_1 \arrow[r, shorten >=-2pt] & X
\end{tikzcd}
\]
along the universal covering map $\widetilde{X} \to X$, we obtain a pushout of free $G$-CW-complexes. The lifted vertex space is induced from $\widetilde{X_1}$ and the lifted cylinder is induced from $\widetilde{Y} \times [0,1].$ The lifted boundary is the disjoint union of two induced $G$-spaces, corresponding to the two embeddings of $H$. Applying \cite[Theorem 2.5 (1-3)]{FriedlLueck2017} to this pushout yields the result that $G$ is $L^2$-acyclic and allows us to calculate that \[\rho_u^{(2)}(G)=(\iota_1)_{\star} \rho_u^{(2)}(G_1)-(\iota_H)_{\star}\rho_u^{(2)}(H)\]  as the cylinder collapses onto either boundary component, and the embeddings of $H$ into $G$ are conjugate, so the cylinder and boundary piece contribute $(\iota_H)_* \rho_u^{(2)}(H)$.

\end{proof}

\begin{corollary}\label{torsion gog}
  Let $G_1, G_2$ and $H$ be $L^2$-acyclic groups of type $\F$ with trivial Whitehead group. 
  \begin{enumerate}
      \item Suppose that $G$ is a group which satisfies the Atiyah conjecture, has trivial Whitehead group, and which splits as the amalgamated free product \[G \cong G_1 \ast_H G_2.\] Let $i_1 \colon G_1 \to G$, $i_2 \colon G_2 \to G$ and $i_3 \colon H \to G$ be the associated embedding maps. 
Then the $L^2$-polytope of $G$ is represented by \[ {i_1}_{*}\mathcal{P}(G_1) + {i_2}_{*}\mathcal{P}(G_2) - {i_3}_{*}\mathcal{P}(H).\]
\item  Suppose that $G$ is a group which satisfies the Atiyah conjecture, has trivial Whitehead group, and which is given by the HNN-extension \[G \cong G_1 *_{H}.\] Let $i_1: G_1 \to G, i_2: H \to G$ be the associated embedding maps. Then the $L^2$-polytope of $G$ is represented by \[{i_1}_{*}\mathcal{P}(G_1)-{i_2}_{*}\mathcal{P}(H)\]
  \end{enumerate}
   \end{corollary}
\begin{proof}
    Apply polytope homomorphism to the conclusions of Lemma \ref{lemma_sum_polytopes}. 
\end{proof}
Finally, we will need the following result relating the thickness of the polytope along a character $\phi$ with the $L^2$-Euler characteristic of the kernel. 

\begin{proposition}[Friedl--L\"{u}ck {\cite[Theorem~3.6(4)]{FriedlLueck2017}}, Funke {\cite[Theorem~3.52]{Funke2018}}]\label{prop:L2Euler}
    Let $G$ be an $L^2$-acyclic group of type $\F$ which satisfies the Atiyah conjecture. Then, for every epimorphism $\phi \colon G \to \Z$, the kernel $\ker \phi$ is $L^2$-finite and
    \[- \chi^{(2)}(\ker \phi) = \thi_{\mathcal{P}(G)}(\phi),\]
    where $\chi^{(2)}(\ker \phi)$ denotes the $L^2$-Euler characteristic of $\ker \phi$.
\end{proposition} 

A more general result in this direction was proven by Jaikin-Zapirain, Kudlinska, S\'anchez-Peralta in \cite{jaikinzapirain2026thurstonnormpolytopessplitting}

\begin{theorem} \cite[Theorem 1.2]{jaikinzapirain2026thurstonnormpolytopessplitting} \label{JZKSP}
    Let $G$ be a torsion-free group of type $\FP_k(\mathbb{Q})$ with trivial $k$-th $L^2$-Betti number and satisfying the Atiyah Conjecture. Then there exists a polytope $P$ such that \[b_k^{(2)}(\ker \phi)=\thi_P(\phi)\]
\end{theorem}

The constructions of these polytopes will be recalled in Section \ref{comp betti}.

\section{$L^2$-invariants of Graphs of Free Abelian Groups} \label{l2inv}
The objective of this section is to study the $L^2$-invariants of  $G=\pi_1(\mathbb{X})$ where $\mathbb{X}=(X,\mathbb{X}_{\bullet},\iota_{\bullet})$ is a graph of groups with underlying graph $X$ a finite graph and such that all edge and vertex groups are free abelian groups of finite, non-zero rank. Some of the results and ideas of this section parallel that of \cite{kudlinska2026thurstonnormcoherentrightangled}.  

\begin{lemma} \label{graph of free abelian}
    Let $G$ be the fundamental group of a finite graph of free abelian groups of finite, non-zero rank.  Then 
\begin{enumerate}[label=(\roman*)]
    \item $G$ is torsion free. 
    \item $G$ satisfies the Atiyah conjecture.
    \item $G$ is of type $\F$.
    \item $G$ is $L^2$-acyclic
\end{enumerate}
    \end{lemma}
    \begin{proof}
    (i) is clear as free abelian groups are torsion-free. The group $G$ is locally indicable and thus satisfies the Atiyah conjecture by \cite[Theorem 1.1]{JaikinZapirainLopezAlvarez2020} giving (ii). For (iii), notice that free abelian groups are of type $\F$ and therefore so is $G$. Finally, (iv) follows by the Mayer-Vietoris sequence for graphs of groups. 
    \end{proof}

\noindent The following lemma will come in handy when proving the lower bound on splitting complexity. 

\begin{lemma}\label{prop_subgroup_Betti_numbers}
   Let $G=\pi_1(\mathbb{X})$ where $\mathbb{X}$ is a finite graph of free abelian groups of finite, non-zero rank. Let $H$ be a non-trivial finitely generated subgroup of $G$. Then $H$ is of type $\F$ and the $L^2$-Betti numbers of $H$ satisfy $b_p^{(2)}(H) = 0$ for every $p \neq 1$.
\end{lemma}

\begin{proof}
    See the proof of \cite[Corollary 4.6]{kudlinska2026thurstonnormcoherentrightangled}. 
\end{proof}

We will be interested in $\ker \phi$ where $\phi:G \onto \mathbb{Z}$ is an epimorphism. The $L^2$-homology of $\ker \phi$ will be seen to concentrate in the first degree. 

\begin{lemma} \label{ker homology}
    Let $G \not\cong \mathbb{Z}$ be the fundamental group of a finite graph of free abelian groups (of finite, non-zero rank) and $\phi: G \to \mathbb{Z}$ be a homomorphism. Then for every $p \neq 1$, $b_p^{(2)}(\ker \phi)=0$.
\end{lemma}
    \begin{proof}
   See the proof of \cite[Lemma 4.8]{kudlinska2026thurstonnormcoherentrightangled}. 
\end{proof}
\medskip

The following lemma will enable us to induct on the number of edges of the underlying graph in constructing the minimal complexity splitting. 

\begin{lemma}\label{amalgam} Let $G,G_1,G_2,G_e$ be $L^2$-acyclic groups of type $\F$ satisfying the Atiyah conjecture and suppose that they all have trivial Whitehead groups.  
\begin{enumerate}[label=(\roman*)]
    \item If $G=G_1 * _{G_e} G_2$ and $\phi: G \to \mathbb{Z}$ is a homomorphism vanishing on $G_e$ such that $\phi(G_i)=d_i\mathbb{Z}$ with $d_i \geq 0$ and  $K_i = \ker \phi|_{G_i} = \ker \phi \cap G_i$ for $i=1,2$. Then 
\[   d\chi^{(2)}(\ker \phi)=d_1\chi^{(2)}(K_1)+d_2\chi^{(2)}(K_2)\] 
    \item If $G$ is the HNN-extension $G=G_1*_{G_e}$ and $\phi:G \to \mathbb{Z}$ is a homomorphism vanishing on $G_e$ such that $\phi(G_1)=d_1\mathbb{Z}$ and $\phi(G)=d\mathbb{Z}$ with$d,d_1 \geq 0$. Then \[d\chi^{(2)}(\ker \phi)=d_1\chi^{(2)}(\ker \phi \cap G_1).\]
\end{enumerate}

\end{lemma}
\begin{proof}
We prove (i); the proof of (ii) is similar. It suffices to prove the statement in the case that $\phi$ is an epimorphism. By Lemma \ref{lemma_sum_polytopes}, the $L^2$-polytope of $G$ is represented by \[ {i_1}_{*}\mathcal{P}(G_1) + {i_2}_{*}\mathcal{P}(G_2) - {i_3}_{*}\mathcal{P}(G_e),\]  where $i_1: G_1 \to G, i_2:G_2 \to G, i_3:G_e \to G$ are the associated embedding maps. Then as the thickness function $\thi_{\bullet}(\phi):\mathfrak{P}_T(G) \to \mathbb{R}$ is a homomorphism
\begin{align}
\thi_{\mathcal{P}(G)}(\phi)
&= \thi_{\phi}(i_{1*}\mathcal{P}(G_1))
 + \thi_{i_{2*}\mathcal{P}(G_2)}(\phi)
 - \thi_{i_{3*}\mathcal{P}(G_e)}(\phi) \\
&= \thi_{\mathcal{P}(G_1)}(\phi\vert_{G_1})
 + \thi_{\mathcal{P}(G_2)}(\phi\vert_{G_2})
 - \thi_{\mathcal{P}(G_e)}(\phi\vert_{G_e}). \\
 &= \thi_{\mathcal{P}(G_1)}(\phi\vert_{G_1} )
 + \thi_{\mathcal{P}(G_2)}(\phi\vert_{G_2})
\end{align}
where the final line follows from the fact that $\thi_{\bullet}(\phi \vert _{G_e})=0$.  

 If $d_i=0$, then $\chi^{(2)}(K_i)=-\thi_{\mathcal{P}(G_i)} (\phi \vert G_i)= 0$ by Proposition \ref{prop:L2Euler} . If $d_i \neq 0$, let $\psi_i = \frac{\phi \vert _{G_i}}{d_i}: G_i \onto \Z$ be an epimorphism such that by Proposition \ref{prop:L2Euler}, \[-\chi^{(2)}(K_i)=\thi_{\mathcal{P}(G_i)} (\psi) = \frac{1}{d_i} \thi_{\mathcal{P}(G_i) }(\phi \vert _{G_i}).\] Then again by Proposition \ref{prop:L2Euler}, $-\chi^{(2)}(\ker \phi)=\thi_{\mathcal{P}(G)}(\phi)$ and combining these gives the desired conclusion.
\end{proof}

For a graph of groups $\mathbb{X}=(X,\mathbb{X}_{\bullet},\iota_{\bullet})$, let $V_1(X) = \{v \in V(X) \hspace{0.25em} \mid  \hspace{0.25em}  \mathbb{X}_v \cong \mathbb{Z}\}$ and $E_1(X) = \{e \in E^{+}(X) \hspace{0.25em} \mid \hspace{0.25em} \mathbb{X}_e \cong \mathbb{Z}\}$ and for each $v \in V_1(X)$ (resp. $e \in E_1(X)$), let $g_v$ (resp. $g_e$) be a generator of $\mathbb{X}_v$ (resp. $\mathbb{X}_e)$.

\begin{proposition} 
\label{l2torsion}
    Let $G=\pi_1(\mathbb{X})$ with $\mathbb{X}=(X,\mathbb{X}_{\bullet}, \iota_{\bullet})$ be a finite graph free abelian groups (of finite, non-zero rank).  Then $\operatorname{Wh}(G)$ is trivial and the universal $L^2$-torsion of $G$ is given  by \[\rho_u^{(2)}(G)=\sum_{v \in V_1(X)} [\iota_v(g_v)-1]-\sum_{e \in E_1(X)} [\iota_e(g_e)-1]\] in $\operatorname{Wh}^{w}(G)$. 
\end{proposition}
\begin{proof}
We first show that $\operatorname{Wh}(G)=0$. The class $\mathrm{Cl}$ defined in \cite[Definition 19.2]{waldhausen1978} contains finitely generated free abelian groups which are all regular coherent. The class $\mathrm{Cl}$ is closed under amalgamated products and HNN extensions over regular coherent subgroups. Choosing a maximal tree in $X$, we obtain $G$ from its vertex groups by finitely many amalgamated free products and HNN extension over its edge groups. Therefore $\operatorname{Wh}(G)=0$ by \cite[Theorem 19.4]{waldhausen1978}. Moreover, for all the subgroups that will be considered below, we have vanishing of Whitehead group by the same result. This in particular means that we may apply Lemma \ref{lemma_sum_polytopes}. 

We will prove the result by induction on the number of edges of the underlying graph.  Indeed if $X$ has no edges, the result follows by Example \ref{ex_torsion_abelian}. Now suppose $X$ has $n \geq 1$ edges and that the result is true for any fundamental group of finite graphs of free abelian groups (of finite non-zero rank) with $\leq n-1$ edges. Let $\tilde{e}$ be an edge of $X$. If $\tilde{e}$ is a separating edge, we may write $G \cong G_1 *_{\mathbb{X}_{\tilde{e}}} G_2$ where $G_i=\pi_1(\mathbb{X}_i)$ with $X_i=(V_i,E_i)$ the connected components of $X-\tilde{e}$ each having at most $n-1$ edges. Then $G_1,G_2$ satisfy the hypotheses in Lemma \ref{lemma_sum_polytopes} by Lemma \ref{graph of free abelian} as each are a fundamental group of finite graph of finite, non-zero rank free abelian groups. The edge group $\mathbb{X}_{\tilde{e}}$ is non-trivial and free abelian and is therefore also $L^2$-acyclic and of type $\F$. Therefore by (i) of Lemma \ref{lemma_sum_polytopes} \begin{equation} \label{split} \rho_u^{(2)}(G) =(\iota_1)_{*} \rho_u^{(2)}(G_1)+(\iota_2)_{*} \rho_u^{(2)}(G_2)-({i_{\mathbb{X}_e})}_{*}\rho_u^{(2)}(\mathbb{X}_{\tilde{e}}) \end{equation} where $(\iota_i),\iota_*$ are induced by subgroup inclusions. 
Then, by the inductive hypothesis, we have for $i=1,2$, 
\begin{equation}\label{ind} (\iota_i)_*\rho_u^{(2)}(G_i) \simeq (\iota_i)_* \left(\sum_{\substack{v \in V_i(X) \\ n_v=1}} [\iota_v(g_v)-1] -\sum_{\substack{e \in E_i^{+}(X)\\n_e=1}} [\iota_e(g_e)-1]\right) \end{equation} 
\noindent Finally, by Example \ref{ex_torsion_abelian}, \[\iota_* \rho_u^{(2)}(\mathbb{X}_e) = \begin{cases}
   [\iota_e(g_{\tilde{e}})-1] & \text{ if } n_{\tilde{e}}=1  \\
    0 & \text{ if } n_e \geq 2
\end{cases} \] and combining this with (\ref{split}) and (\ref{ind}) gives the desired conclusion. The case where $\tilde{e}$ is non-separating is similar and can be proved using (ii) of Lemma \ref{lemma_sum_polytopes}.
\end{proof}
\begin{corollary}\label{L^2-polytope misc}
    Let $G=\pi_1(\mathbb{X})$ with $(X,\mathbb{X}_{\bullet},\iota_{\bullet})$  a finite graph of free abelian groups (of finite, non-zero rank). Then the $L^2$-polytope of $G$ is represented by
    \[\sum_{{e \in E_1(X)}} [o,\pi(g_e)]-\sum_{\substack{v \in V_1(X) \\ }} [o,\pi(g_v)]\] where $\pi$ is the natural map $G \to H_1(G;\mathbb{R})$.
\end{corollary}
\begin{proof}
Apply polytope homomorphism to Proposition \ref{l2torsion}.  
\end{proof}

\begin{corollary} \label{thick misc}
If $G$ is as above and $\phi:G \to \mathbb{Z}$ is a homomorphism, the thickness of $\phi$ along the $L^2$-polytope of $\phi$ is given by \[
\sum_{e \in E_1(X)} |\phi(g_e)|-\sum_{v \in V_1(X)} |\phi(g_v)|
\]
\end{corollary}
\begin{proof}
    We get the desired by Corollary \ref{L^2-polytope misc} and the fact that $\thi_{\bullet}(\phi): \mathfrak{P}_{T}(G) \to \mathbb{R}$ is a homomorphism.
\end{proof}

\begin{proposition} \label{single polytope}
    Let $G \not\cong \mathbb{Z}$ be the fundamental group of a finite graph of free abelian groups (of finite, non-zero rank). Then $\mathcal{P}(G)$ is a single polytope. 
\end{proposition}
\begin{proof}
Suppose $G=\pi_1(X,\mathbb{X}_{\bullet},\iota_{\bullet})$ with $\mathbb{X}$ such a graph of groups. We will again induct on the number of edges of $X$. Indeed if $E(X) = \varnothing$, then we get the desired conclusion by Example \ref{ex_torsion_abelian}. Now suppose that the result is true for all $X$ such that $|E^+(X)| \leq n-1$. Suppose $|E^+(X)|=n \geq 1$. Let $e$ be an edge of $X$. \\

\noindent \textit{Case 1.} Firstly suppose that $e$ is a non-separating edge. Then we get a graph-of-groups splitting $G \cong G_1*_{\mathbb{X}_e}$ where $G_1 =\pi_1(\mathbb{X}_1,\mathcal{T}_1)$ and $X_1 = X-e$ has $\leq n-1$ edges and such that $G_1$ is the fundamental group of a finite graph of finite, non-zero rank free abelian groups. As earlier,
\[\mathcal{P}(G) \simeq (\iota_1)_{*}\mathcal{P}(G_1) - \iota_{*} \mathcal{P}(\mathbb{X}_e).\] If the rank of $\mathbb{X}_e$ is strictly greater than $1$, then $\mathbb{X}_e$ injects into $G_1$ and thus $G_1 \not\cong \mathbb{Z}$ and we are done by induction and the fact that $\mathcal{P}(\mathbb{X}_e)$ is trivial. On the other hand if $\mathbb{X}_e \cong \mathbb{Z}$, then $-\iota_{*}\mathcal{P}(\mathbb{X}_e) = [o,\pi(g_e)]$ where $g_e$ is a generator for $\mathbb{X}_e$ and $\pi$ is the natural map $G \to H_1(G;\mathbb{Z}) \otimes \mathbb{R}$. This is a single polytope, so unless $G_1 \cong \mathbb{Z}$, we are again done by induction. If $G_1 \cong \mathbb{X}_e \cong \mathbb{Z}$, then $G$ is a Baumslag-Solitar group, say $G \cong \operatorname{BS}(m,n) = \langle a,t \hspace{0.25em} | \hspace{0.25em} ta^mt^{-1}=a^n \rangle$. Then $\mathcal{P}(G) \simeq [0,m\pi(a)]-[0,\pi(a)] = (|m|-1)[0,\pi(a)]$ is a single polytope by Corollary \ref{L^2-polytope misc}. \\

\noindent \textit{Case 2.} Suppose now that $e$ is a separating edge. If $X_1,X_2$ are the connected components of $X-e$, we get a graph-of-groups splitting $G \cong G_1 * _{\mathbb{X}_e} G_2$ where $G_i = \pi_1(\mathbb{X}_i,\mathcal{T}_i)$ with $\mathbb{X}_i$ a graph of free abelian groups of finite, non-zero rank. If $\mathbb{X}_e$ has rank $\geq 2$, then $G_1,G_2 \not\cong \mathbb{Z}$ and we are done as earlier. Suppose now that $\mathbb{X}_e \cong \mathbb{Z}$. We are done as above unless, without loss of generality, $G_1 \cong \mathbb{Z}$ or $G_2 \cong \mathbb{Z}$. Suppose first that both $G_1$ and $G_2$ are isomorphic to $\mathbb{Z}$. Then $G$ is an amalgamated free product of two copies of $\mathbb{Z}$ over $\mathbb{Z}$ so $G = \langle a,b \hspace{0.25em} | a^m=b^n \rangle$ for some nonzero integers $m,n$. Replacing $a$ or $b$ by its inverse if necessary, we may assume that $m,n > 0$. If either is equal to $1$, then $G \cong \mathbb{Z}$ contrary to our assumption, so we have $m,n \geq 2$. Let $d = gcd(m,n)$. Then $G_{\operatorname{ab}} = \mathbb{Z}^2/\langle(m,-n)\rangle \cong \mathbb{Z} \oplus \mathbb{Z}/d\mathbb{Z}$ so $G_{\operatorname{fab}} = \mathbb{Z}$ with generator $h$ such that \[\pi(a)=\frac{n}{d} \cdot h, \pi(b)=\frac{m}{d} \cdot h.\] Then \[\mathcal{P}(G) \simeq [0,m\pi(a)]-[0,\pi(a)]-[0,\pi(b)] =\left[0, \frac{mn-m-n}{d} \cdot h\right]\] is a single polytope. Finally, suppose that $G_1 \cong \mathbb{Z}$ and $G_2 \not\cong \mathbb{Z}$. Then $\mathcal{P}(G_2)$ is a single polytope and \[\mathcal{P}(G)\simeq (\iota_1)_{*} \mathcal{P}(G_1)+(\iota_2)_*\mathcal{P}(G_2)-\iota_* \mathcal{P}(\mathbb{X}_e)\] as earlier. Thus it suffices to show that $(\iota_1)_*\mathcal{P}(G_1)-\iota_* \mathcal{P}(\mathbb{X}_e)$ is a single polytope. Indeed, \[(\iota_1)_* \mathcal{P}(G_1)-\iota_* \mathcal{P}(\mathbb{X}_e) = [o,\pi(g_e)]-[o,\pi(g_v)]\] by Example \ref{ex_torsion_abelian} where $g_e$ is the generator of $\mathbb{X}_e$ and $g_v$ is the generator of $G_1$. Now, if upon identifications with $\mathbb{Z}$, the inclusion $\mathbb{X}_e \hookrightarrow G_1$ is given by multiplication by $n$, then we have \[(\iota_1)_* \mathcal{P}(G_1)-\iota_* \mathcal{P}(\mathbb{X}_e)  = (|n|-1)[o,\pi(g_v)]\] which is a single polytope. 
\end{proof}

\section{Splitting Complexity and $L^2$-Euler Characteristic}
\subsection{Efficient splittings}

A graph of groups $\mathbb{X}$ is said to be of \emph{finite type} if the underlying graph is finite and every edge and vertex group is of type $\FP$.

Let $\phi \colon G \to \Z$ be a homomorphism. A graph-of-groups splitting $G \cong \pi_1(\mathbb{X})$ is said to be \emph{dual} to $\phi$ if every vertex group is identified with a subgroup of $\ker \phi$.

\begin{definition}\cite[Definition 5.1]{kudlinska2026thurstonnormcoherentrightangled} \label{def:complexity_of_Gtree} Let $G$ be a group and let $\phi \colon G \to \Z$ be a homomorphism. 
   The \textit{complexity} of a single-vertex graph-of-groups splitting $G \cong \pi_1(\mathbb{X})$ of finite type which is dual to $\phi$ is 
\[c(\mathbb{X}; \phi) = - \sum_{e \in E^{+}(X)} |\phi(t_e)|\chi(\mathbb{X}_e),\]
where $t_e \in G$ is the group element corresponding to the edge $e \in E^{+}(X)$.
\end{definition}

We now prove the existence of a minimal complexity splitting (that it is minimal will be seen later). 

\begin{proposition} \label{construction}
    Let $G=\pi_1(\mathbb{X})$ where $\mathbb{X}=(X,\mathbb{X}_{\bullet},\iota_{\bullet})$ is a finite reduced graph of free abelian groups (of finite, non-zero rank). Let $\phi \colon G \to \mathbb{Z}$ be a homomorphism with $\phi(G)=d\mathbb{Z}$ and $d \geq 0$. Then there is a single-vertex splitting $G \cong \pi_1(\mathbb{X}',X')$ of finite type which is dual to $\phi$ and such that the following are satisfied:
\begin{enumerate}
    \item $\ker \phi \cap \mathbb{X}_{v}$ is identified with a subgroup of $\mathbb{X}_{v'}$ for all vertices $v \in V(X)$ where $v'$ is the unique vertex of $X'$ 
    \item $ c(\mathbb{X}';\phi)=-d\chi^{(2)}(\ker \phi)$.
\end{enumerate}
\end{proposition}

\begin{proof}
    The case $d=0$ is clear. We prove the case $d=1$ (i.e. where $\phi$ is an epimorphism) which suffices by rescaling. The case with no edges is clear. 

     Firstly, we deal with the case where $G \cong \mathbb{X}_v*_{\mathbb{X}_e}$ is an ascending HNN-extension with $\mathbb{X}_v \cong \mathbb{X}_e \cong \mathbb{Z}^k$ free abelian groups, then $\Sigma(\mathbb{X}_v)=S(\mathbb{X}_v)$ so by Lemma \ref{ascending HNN}, $S(G,\mathbb{X}_v)^{c} \subseteq \Sigma(G)$. \\
    
     \textit{Case 1.1.} Suppose $k \geq 2$. If $\phi \vert _{\mathbb{X}_v} =0$, then $G = \mathbb{X}_v*_{\mathbb{X}_e}$ is a single-vertex splitting of $G$ of finite type dual to $\phi$ such that (1) is clearly satisfied and \[c(\mathbb{X};\phi)=-|\phi(t_e)|\chi(\mathbb{X}_e)=0 = \thi_{\mathcal{P}(G)}(\phi) = -\chi^{(2)}(\ker \phi)\] because $\mathcal{P}(G)$ is trivial (e.g. by Corollary \ref{L^2-polytope misc}). On the other hand, if $\phi \vert _{\mathbb{X}_v} \neq 0$, then as $S(G,\mathbb{X}_v)^c \subseteq \Sigma(G)$, we get that $[\phi],[-\phi] \in \Sigma(G)$ and thus $\ker \phi$ is finitely generated. By Lemma \ref{prop_subgroup_Betti_numbers}, $\ker \phi$ is of type $\F$. Then the HNN-extension $G=\ker \phi *_{\ker \phi}$ is a graph-of-groups splitting of $G$ of finite type dual to $\phi$ with complexity \[c(\mathbb{X'};\phi) = -|\phi (t_e)|  \cdot \chi(\ker\phi) = -\chi(\ker \phi)=-\chi^{(2)}(\ker \phi)\] where $t_e \in G$ is the group element corresponding to the edge $e \in E^{+}(X)$. Moreover, (1) is clearly satisfied. \\

     \textit{Case 2.1.} Suppose $k=1$. Then $G \cong BS(1,n) = \langle a,t \vert tat^{-1}=a^n\rangle$ for some $n \in \mathbb{Z} \backslash \{0\}$. If $n=1$, then $G \cong \mathbb{Z}^2$ and we are done. Otherwise, if $n \neq 1$ any character $\phi: G \onto \mathbb{Z}$ must have $\phi(a)=0$ and thus $\mathbb{X}_v \leq \ker \phi$. Then,  $G=\mathbb{Z}*_{\mathbb{Z}}$ is a single-vertex splitting of $G$ of finite type dual to $\phi$ such that (1) is satisfied and \[c(\mathbb{X};\phi)=0 = (n-1)|\phi(a)| = \thi_{\mathcal{P}(G)}(\phi) = -\chi^{(2)}(\ker \phi),\] \\ where the expressions for the thickness of the character along the $L^2$-polytope follow from Lemma \ref{prop:L2Euler} and Corollary \ref{thick misc}. \\
    
 Suppose henceforth that $\mathbb{X}$ is not an ascending HNN-extension. If for all edges $e \in E(X)$ it is true that $\phi|_{\mathbb{X}_e} \neq 0$, then Corollary \ref{BNS} implies that $[\phi],[-\phi] \in \Sigma(G)$ and therefore $\ker \phi$ is finitely generated. Then as above, by Lemma \ref{prop_subgroup_Betti_numbers}, $\ker \phi$ is of type $\F$ and the HNN-extension $G = \ker \phi * _{\ker \phi}$ is a graph-of-groups splitting of $G$ of finite type dual to $\phi$ such that (1) is satisfied and complexity $c(\mathbb{X'};\phi)=-\chi^{(2)}(\ker \phi)$ where $t_e \in G$ is the group element corresponding to the edge $e \in E^{+}(X')$. \\

  Suppose now that $e \in E(X)$ is such that $\phi \vert _{\mathbb{X}_e} = 0$ and that the result is true for all graphs of groups with $\leq n-1$ edges for some $n \geq 1$. Suppose $X$ has $n$ edges. \\
 
  \textit{Case 2.1.} Firstly, consider the case where $e$ is a separating edge between vertices $u_1 \neq u_2$ in $V(X)$. Then, let $X_i$ be the connected component of $u_i$ in $X - e$. This gives a graph-of-groups splitting $G \cong \pi_1(\mathbb{X}_1,\mathcal{T}_1)*_{\mathbb{X}_e} \pi_1(\mathbb{X}_2,\mathcal{T}_2)$. Suppose that $\phi \vert _{\pi_1(\mathbb{X}_i)} = d_i\mathbb{Z}$, $d_i \geq 0$. As $X_i$ has fewer than $n$ edges, there exists a single-vertex splitting $\pi_1(\mathbb{X}_i) \cong \pi_1(\mathbb{X}'_{i},v_i')$ of finite type dual to $\phi \vert _{\pi_1(\mathbb{X}_i)}$ such that $\ker \phi \cap (\mathbb{X}_i)_{v}$ is identified with a subgroup of $(\mathbb{X}_i')_{v_i}$ for each $v \in V(X_i)$ and   $c(\mathbb{X}_i';\phi)=-d_i\chi^{(2)}(\ker \phi \cap \pi_1(\mathbb{X}_i))$. Then, as $(\mathbb{X}_i)_e \leq \ker \phi \cap (\mathbb{X}_i)_{u_i}$ is identified with a subgroup of $(\mathbb{X}_i')_{v_i}$, we may replace $\mathbb{X}_i$ with the single-vertex splitting $\mathbb{X}_i'$. Then collapsing the edge $e$ gives a single-vertex splitting $\mathbb{X}'',$ $G \cong \pi_1(\mathbb{X}'',v'')$ of finite type dual to $\phi$ such that \[c(\mathbb{X}'';\phi)=c(\mathbb{X}_1';\phi)+c(\mathbb{X}_2';\phi)=-d_1\chi^{(2)}(\ker \phi \cap \pi_1(\mathbb{X}_1))-d_2\chi^{(2)}(\ker \phi \cap \pi_1(\mathbb{X}_2)) \] This agrees with $-\chi^{(2)}(\ker \phi)$ by applying Lemma \ref{amalgam} (i) to $G_i = \pi_1(\mathbb{X}_i), G_e=\mathbb{X}_e$. Thus (2) is satisfied. Moreover, for each vertex of $X$, $v$ is a vertex of $X_i$ for some $i$ and thus $\ker \phi \cap (\mathbb{X}_i)_{v} = \ker \phi \cap \mathbb{X}_v$ is identified with a subgroup of $(\mathbb{X}'_i)_{v_i}$
 and thus of $\mathbb{X}''_{v''}$. Hence (1) is also satisfied. 

\medskip

 \textit{Case 2.2.} Now assume that $e$ is a non-separating edge incident to $u \in V(X)$. Then $X-e$ is connected; this gives a graph-of-groups splitting $G \cong \pi_1(\mathbb{X}_1,\mathcal{T}_1)*_{\mathbb{X}_e}$ where $X_1 = X-e$.  Suppose that $\phi \vert _{\pi_1(\mathbb{X}_1)} = d\mathbb{Z}$ with $d \geq 0$. As $X_1$ has $n-1$ edges, there exists a single-vertex splitting $\pi_1(\mathbb{X}_1) \cong \pi_1(\mathbb{X}_1',v_1)$ of finite type dual to $\phi \vert _{\pi_1(\mathbb{X}_1)}$ such that $\ker \phi \cap (\mathbb{X}_1)_{v}$ is identified with a subgroup of $(\mathbb{X}_1')_{v_1}$ for each $v \in V(X_1)$ and $c(\mathbb{X}_1'; \phi)=-d\chi^{(2)}(\ker \phi \cap \pi_1(\mathbb{X}_1))$. Then, as $(\mathbb{X}_i)_e \leq \ker \cap (\mathbb{X}_i)_u$ is identified with a subgroup of $(\mathbb{X}_1')_{v_1}$, we may replace $\mathbb{X}_1$ with the single-vertex splitting $\mathbb{X}_1'$ which along with the loop edge gives a single-vertex splitting $G \cong \pi_1(\mathbb{X}'',v'')$ of finite type dual to $\phi$ such that 
\[c(\mathbb{X}'';\phi)=c(\mathbb{X}_1';\phi)-|\phi(t_e)|\chi(\mathbb{X}_e)=-d\chi^{(2)}(\ker \phi \cap \pi_1(\mathbb{X}_1))=-\chi^{(2)}(\ker \phi) \] as $\mathbb{X}_e$ is a free abelian group and  by Lemma \ref{amalgam} (ii) applied to  $G_1=\pi_1(\mathbb{X}_1), G_e=\mathbb{X}_e$. Thus (2) is satisfied. Moreover, for each vertex $v$ of $X$, $v \in V(X-e)$ and thus $\ker \phi \cap (\mathbb{X}_1)_{v} = \ker \phi \cap \mathbb{X}_v$ is identified with a subgroup of $(\mathbb{X}_1')_{v_1}$ and thus of $\mathbb{X}''_{v''}$. Hence (1) is also satisfied. 
\end{proof}

\subsection{Thurston Norm for Graphs of Free Abelian Groups}
\begin{definition}[Splitting complexity]\label{def:splitting_complexity}
    Let $G$ be a group and $\phi \colon G \to \Z$ be a non-trivial homomorphism. The \emph{splitting complexity of $G$ along $\phi$} is defined to be 
    \[ c(G; \phi) = \inf_{\mathbb{X}} c(\mathbb{X}; \phi),\]
    where the infimum is taken over all single-vertex splittings $G \cong \pi_1(\mathbb{X})$ of finite type which are dual to $\phi$. If no such splitting exists then we set $c(G; \phi) = \infty$.
\end{definition}

Firstly, we recall the main ingredient for the lower bound on minimal complexity from \cite{kudlinska2026thurstonnormcoherentrightangled}. 
\begin{proposition}[Kudlinska {\cite[Proposition 5.5]{kudlinska2026thurstonnormcoherentrightangled}}]\label{prop_L2Betti}
    Let $G$ be a torsion-free group which satisfies the Atiyah conjecture and let $\phi \colon G \to \Z$ be an epimorphism. Let $G \cong \pi_1(\mathbb{X})$ be a graph-of-groups splitting where the underlying graph $X$ has a single vertex $v$ and for each edge $e \in E(X)$, $t_e \in G$ is the corresponding group element. Fix a positive integer $n$.
    
     Suppose that the vertex group $\mathbb{X}_v$ is identified with a finitely generated subgroup of $\ker \phi$ and $\phi(t_e) \neq 0$ for all $e \in E(X)$. Moreover, assume that $b_{n-1}^{(2)}(\mathbb{X}_e) = 0$ for all $e \in E(X)$ and $\sum_{e \in E^{+}(X)} \lb_n(\mathbb{X}_e) = \lb_n(\mathbb{X}_v)$. Finally, suppose that $b_{n+1}^{(2)}(H) = 0$ for every finitely generated subgroup $H \leq G$.
    
     Then, 
\[ \lb_n(\ker \phi) \leq \sum_{e \in E^{+}(X)} |\phi(t_e)| \cdot \lb_n(\mathbb{X}_e). \qedhere\]
\end{proposition}

\medskip
We now prove the main results of this section. 
\mainprop*

\begin{proof}
     The case of $G=\mathbb{Z}$ is easy, assume henceforth that $G \not\cong \mathbb{Z}$. Then $G$ is seen to be one-ended. Note that $G$ is torsion-free and satisfies the Atiyah conjecture by Proposition \ref{graph of free abelian}. Then by Proposition \ref{construction}, there exists a single-vertex splitting of finite type which is dual to $\phi$, $G \cong \pi_1(\mathbb{X})$, such that
    $c(\mathbb{X};\phi)=-\chi^{(2)}(\ker \phi)$. 
    This proves the upper bound \[- \chi^{(2)}(\ker \phi) \geq \inf_{\mathbb{X}} c(\mathbb{X}; \phi).\]

    We now prove the lower bound. First note that the $L^2$-Betti numbers of $\ker \phi$ vanish in every degree not equal to one by Lemma \ref{ker homology}. Hence, the $L^2$-Euler characteristic of the kernel is \[\chi^{(2)}(\ker \phi) = -b_1^{(2)}(\ker \phi).\] Moreover by Proposition \ref{graph of free abelian}, $b_p^{(2)}(G) = 0$ for every $p \geq 0$. Hence $\chi(G) = 0$.

    Let $G \cong \pi_1(\mathbb{X})$ be a single vertex splitting of finite type which is dual to $\phi$. Since $\chi(G) = 0$, we have that 
    \[\chi(\mathbb{X}_v) = \sum_{e \in E^{+}(X)} \chi(\mathbb{X}_e).\]   The edge and vertex groups of $\mathbb{X}$ are finitely generated. $G$ is one-ended and  therefore all edge groups are nontrivial. Indeed, a trivial loop-edge would exhibit $G$ as an HNN extension over the trivial group contradicting one-endedness. Since $\phi$ is nontrivial and the splitting is dual to $\phi$, the underlying graph has at least one edge and therefore the vertex groups are also nontrivial. It follows then by Corollary \ref{prop_subgroup_Betti_numbers} that $\chi(\mathbb{X}_v) = -b_1^{(2)}(\mathbb{X}_v)$ and $\chi(\mathbb{X}_e) = - b_1^{(2)}(\mathbb{X}_e)$ for every edge $e \in E(X)$. Hence, 
    \[ b_1^{(2)}(\mathbb{X}_v) = \sum_{e \in E^{+}(X)} b_1^{(2)}(\mathbb{X}_e).\] Moreover, by \cref{prop_subgroup_Betti_numbers} we have that $b_{0}^{(2)}(\mathbb{X}_e) = 0$ for every edge $e \in E(X)$, and $b_2^{(2)}(H) = 0$ for every finitely generated subgroup $H \leq G$. Thus, the splitting $G \cong \pi_1(\mathbb{X})$ satisfies all the hypotheses of \cref{prop_L2Betti} for $n = 1$. Hence, we have that 
    \[ b_1^{(2)}(\ker \phi) \leq  \sum_{e \in E^{+}(X)} |\phi(t_e)| \cdot \lb_1(\mathbb{X}_e).\] Thus, 
    \[\begin{split} -\chi^{(2)}(\ker \phi) &\leq - \sum_{e \in E^{+}(X)} |\phi(t_e)| \cdot \chi^{(2)}(\mathbb{X}_e) \\
    &= -\sum_{e \in E^{+}(X)} |\phi(t_e)| \cdot \chi(\mathbb{X}_e) ,\end{split}\]
    where the equality in the second line follows from the fact that each $\mathbb{X}_e$ is of type $\F$ and thus $\chi(\mathbb{X}_e) = \chi^{(2)}(\mathbb{X}_e)$. This proves that
    \[ -\chi^{(2)}(\ker \phi) \leq c(\mathbb{X}; \phi).\]
    Hence, 
    \[ - \chi^{(2)}(\ker \phi) \leq \inf_{\mathbb{X}} c(\mathbb{X}; \phi),\]
    where the infimum is taken over all single-vertex splittings of $G$ of finite type which are dual to $\phi$. 
\end{proof}

\mainthm*
\begin{proof}

    By Proposition \ref{single polytope}, the $L^2$-polytope $\mathcal{P}(G)$ exists and is a single polytope. Hence, by \cref{lemma:polytope_seminorm}, the map 
    \[ \begin{split} H^1(G; \RR) &\to \RR  \\
    \phi &\mapsto \mathrm{th}_{\phi}(\mathcal{P}(G))\end{split} \]
    determines a seminorm on $H^1(G; \RR)$. We define $\| \phi \|_T = \mathrm{th}_{\phi}(\mathcal{P}(G))$ for all $\phi \in H^1(G; \RR)$.
    
    By \cref{prop:L2Euler} and Theorem \ref{thm:general case}, if $\phi \colon G \to \Z$ is an epimorphism then 
    \begin{equation}\label{eq:L2_Euler_equality}\mathrm{th}_{\phi}(\mathcal{P}(G)) = - \chi^{(2)}(\ker \phi) = c(G; \phi).\end{equation} Moreover, by \cite[Lemma 5.7]{kudlinska2026thurstonnormcoherentrightangled}, it follows that for every non-zero integer $k \in \Z$, 
    \[c(G, k \cdot \phi) = |k| \cdot c(G; \phi).\]
    Hence, for any non-trivial homomorphism $\phi \colon G \to \Z$,
    \[ \| \phi \|_T = c(G; \phi).\]

    Then, it follows by Corollary \ref{prop_subgroup_Betti_numbers} that if the kernel $\ker \phi$ of an epimorphism $\phi \colon G \to \Z$ is finitely generated, then it is of type $\F$. Hence, 
    \[\chi^{(2)}(\ker \phi) = \chi(\ker \phi), \]
    and the final part of the Theorem follows by \eqref{eq:L2_Euler_equality}.

    Finally, we note that there is a unique function $\| \cdot \|_T$ with the given properties, since every such function is determined by $c(G; \phi)$ on a dense subset of $H^{1}(G;\RR)$. Moreover, for any automorphism $\Theta \colon G \to G$, we have that 
    \[ \chi^{(2)}(\ker (\phi \circ \Theta)) = \chi^{(2)}(\Theta^{-1}(\ker \phi)) = \chi^{(2)}(\ker \phi).\] Hence it must be the case that $\| \cdot \|_T$ is $\Theta$-invariant.
    
    \end{proof}
\section{Right-angled Artin groups}
Let $L$ be a finite flag complex and let $V(L)$ denote the set of vertices and $E(L)$ the set of edges of $L$. The \emph{\raag (RAAG) associated to $L$} is the group $A_L$ given by the presentation  \[A_L = \langle g_v, v\in V(L) \mid [g_{v_i}, g_{v_j}] = 1 \text{ whenever }(v_i, v_j) \in E(L) \rangle.\] 
We call the set $\{g_v \mid v \in V(L)\}$ the \emph{standard generators} of $A_L$. We follow the convention that $A_{\emptyset}$ is the trivial group.

\begin{remark}
    For the remainder of this article, unless otherwise stated, every flag complex will be assumed to be finite.
\end{remark}

\begin{definition}
    Let $A_L$ be the right-angled Artin group associated to the flag complex $L$ with vertex generators $S=\{s_1,\cdots,s_n\}$. Then, the \textit{Salvetti complex} $T_L$ associated to $L$ is constructed as follows. Begin with a wedge of circles labelled by $s_1,\cdots, s_n$. For each edge between $s_i$ and $s_j$ in $L$, attach a square along $s_is_js_i^{-1}s_j^{-1}$. More generally, whenever $\{s_{i_1},\cdots,s_{i_k}\}$ span a $(k-1)$ simplex in $L$, attach a $k$-torus corresponding to the associated set of pairwise commuting generators. 
\end{definition}
This is a $K(A_L,1)$-complex by \cite{CharneyDavis1995}. 

If $X$ is a simplicial complex, we write $\tilde{b}_i(X)$ to denote the rational rank of the reduced homology of $X$. The $L^2$-Betti numbers of right-angled Artin groups have been calculated by Davis--Leary:

\begin{theorem}[Davis--Leary \cite{DavisLeary2003}]\label{thm_l2_RAAGs}
Let $A_L$ be a \raag defined by the flag complex $L$. Then for every $p \in \Z$, the $p$-th $L^2$-Betti number of $A_L$ is 
    \[b_p^{(2)}(A_L) = \tilde{b}_{p-1}(L).\]
\end{theorem}

\section{Twisted $L^2$-Betti Numbers and Polytopes for RAAGs } \label{comp betti}

The goal of this section is to prove Theorem \ref{JZKSP polytopes} and, along the way, prove Theorem \ref{l2 betti}. 
\subsection{Polytopes of JZKSP and Their Shadows} \label{JZKSP polytopes sub}
We begin by recalling the construction of the polytopes defined in \cite{jaikinzapirain2026thurstonnormpolytopessplitting} . Let $G$ be a torsion-free group of type $\FP_k(\mathbb{Q})$ with trivial $k$-th $L^2$-Betti number that satisfies the Atiyah conjecture. 
Then, the Linnell ring $\mathcal{D}:=\mathcal{D}(\mathbb{Q}G)$ is a division ring.

Suppose $U$ is a normal subgroup of $G$ such that $H:=G/U$ is a finite rank free abelian group and
\[
\eta\colon H\twoheadrightarrow A
\]
is an epimorphism onto a finite rank free abelian group $A$.  
Set $W:=\ker\bigl(G\to H\xrightarrow{\eta}A\bigr).$
Let $\mathcal{D}_W$ be the division closure of $\mathbb{Q}W$ in
$\mathcal{D}$, and let $S_W$ be the subring of $\mathcal{D}$ generated by $\mathcal{D}_W$ and $G$, such that $S_W$ is isomorphic to $\mathcal{D}_W*A$. Since $\mathcal{D}$ is the Ore division ring of fractions of $\mathcal{S}_W$, Lemma \ref{lemma_polytope_hom} gives a map $\mathcal{P}_T: \mathcal{D}_{\text{ab}}^{\times} \to \mathfrak{P}_T(A)$.

Let  $\mathcal{T}_{S_W}$ be the category of finitely generated left $S_W$-modules $N$ such that $\mathcal{D} \otimes_{S_W} N = \{0\}$ and $K_0(\mathcal{T}_{S_W})$ be its Grothendieck group. Quillen produced in \cite{Quillen1973} a long exact sequence in algebraic K-theory 
\[\cdots \to K_1(S_W) \to K_1(\mathcal{D}) \xrightarrow{\partial_W}
K_0(\mathcal{T}_{S_W}) \to K_0(S_W) \to K_0(\mathcal{D}) \to 0\]
and it is argued in \cite{jaikinzapirain2026thurstonnormpolytopessplitting} that $K_0(S_W) \to K_0(\mathcal{\mathcal{D}})$ is an isomorphism and therefore $\partial_W:K_1(\mathcal{D}) \to K_0(\mathcal{T}_{S_W})$ is a surjection. For each $x \in K_0(\mathcal{T}_{S_W})$, choose a lift $d \in K_1(\mathcal{D}) \cong \mathcal{D}_{\text{ab}}^\times$ and set $P_W(x):=\mathcal{P}_T(d)$. By exactness, any two lifts differ by an element in the image of $K_1(S_W)$. Since $\mathcal{P}_T$ vanishes on this image by \cite[Corollary 5.15]{Kielak2020}, $P_W(x)$ is independent of the choice of this lift.

Set $N_k^W:=H_k(G;S_W)$ which belongs to $\mathcal{T}_{S_W}$. The $\FP_k(\mathbb{Q}$ hypothesis and left-Noetherianity give finite generation. By exactness of Ore localisation, its localisation is $H_k(G;\mathcal{D})$ which vanishes because $b_k^{(2)}(G)=0$. Hence, $N_k^W \in \mathcal{T}_{S_W}$. 
\begin{definition}
    The polytope $P_k^W$ associated with $\eta$ in degree $k$ is defined by \[P_k^W:=P_W([N_k^W]) \in \mathfrak{P}_T(A).\]   
\end{definition}

If $\eta=\operatorname{id}_H$, we have $W=U$ and we define $\mathcal{D}_U$ and $S:=S_U$ as above. For general $\eta$, the inclusions $U \hookrightarrow W$ and $\mathcal{D}_U \hookrightarrow \mathcal{D}_W$ induce an inclusion of rings 
\[
\iota_W\colon S\hookrightarrow S_W.
\]


\begin{lemma}\label{polytope naturality}
The module $S_W$ is flat as a right $S$-module.
Extension of scalars therefore defines an exact functor
\[
(\iota_W)_*
:=
S_W\otimes_S-
\colon
\mathcal{T}_{S}\longrightarrow\mathcal{T}_{S_W}.
\]
Moreover, for every $M\in\mathcal{T}_{S}$,
\[
P_W(S_W\otimes_SM)=\eta_*P_{S}(M)
\]
in $\mathfrak{P}_T(A)$. Equivalently, the diagram
\[
\begin{CD}
K_0(\mathcal{T}_{S})
@>{(\iota_W)_*=S_W\otimes_S-}>>
K_0(\mathcal{T}_{S_W})\\
@V{P_{S}}VV
@VV{P_{W}}V\\
\mathfrak{P}_T(H)
@>{\eta_*}>>
\mathfrak{P}_T(A)
\end{CD}
\]
commutes.

Furthermore
\[N_k^W:=H_k(G;S_W)\cong S_W\otimes_SN_k\] and
\[P(N_k^W)=\eta_*P(N_k).\]
\end{lemma}

\begin{proof}
Let $F = \ker(\eta)$ then $0 \to F \to H \xrightarrow{\eta} A \to 0$ splits. Under this splitting, $H \cong F \oplus A$, \[S = \mathcal{D}_U * H \cong (\mathcal{D}_U*F)*A\] so let $R:=\mathcal{D}_U*F$, then the division closure of $R$ in $\mathcal{D}$ is $\mathcal{D}_W$. Thus if $T = R \backslash \{0\}$, then \[\operatorname{Ore}(S,T) \cong \operatorname{Frac}(R)*A \cong \mathcal{D}_W*A = S_W\] which means that $S_W$ is an Ore localisation of $S$ and therefore flat as an $S$-module, as desired. 

Now, let $s \in S$, then using the earlier splitting $H \cong F \oplus A$, write \[s = \sum_{a \in A} r_a\tilde{a}, \hspace{1em} r_a \in \mathcal{D}_U*K\] where $\tilde{a} \in H$ denotes the chosen lift of $a$. Then the coefficient of $a$ in $\iota_W(s) \in S_W$ is the image of $r_a$ under the injective homomorphism $\mathcal{D}_U*K \hookrightarrow \mathcal{D}_W$. Therefore $a \in \operatorname{supp}_A(\iota_W(s)) \iff r_a \neq 0$. On the other hand, $r_a \neq 0$ if and only if there exists $h \in \operatorname{supp}_H(s)$ with $\eta(h)=a$. Thus $\operatorname{supp}_A(\iota_W(s)) = \eta(\operatorname{supp}_H(s))$ and therefore $P_W(\iota_W(s)) = \eta_*P_S(s)$.   
The same equality holds for elements of $\mathcal{D}$, by writing an element as a quotient of two non-zero
elements of $S$. Hence
\[P_W(S_W\otimes_SM)=\eta_*P_S(M)\]
for all $M\in\mathcal{T}_S$. Let $[M]\in K_0(\mathcal T_S)$, and choose
$d\in K_1(\mathcal D)$ such that
$\partial_S(d)=[M]$. 
Then
$\partial_W(d)=[S_W\otimes_S M]$ by naturality of localisation sequences, and combining this with above gives the desired commutative diagram. 

Finally, flatness gives
\[\begin{aligned}
H_k(G;S_W)
&\cong H_k\bigl(S_W\otimes_SC_*(G;S)\bigr)\\
&\cong S_W\otimes_S H_k(G;S)
\end{aligned}\]
for every $k \geq 0$ and so 
\[
N_k^W\cong S_W\otimes_SN_k. 
\] In particular, \[\mathcal{D} \otimes_{S_W} N_k^W \cong \mathcal{D} \otimes_{S_W} (S_W \otimes_SN_k) \cong D\otimes_S N_k =0\] and $N_k^W$ is a finitely generated $S_W$-module, so $N_k^W \in \mathcal{T}_{S_W}$
and applying the naturality statement for polytopes gives
\[
P(N_k^W)=\eta_*P(N_k).
\]
\end{proof}

\begin{remark} \label{shadow thickness}
Let $\eta: H \twoheadrightarrow A$ be an epimorphism onto a finite rank free abelian group as earlier and let $\pi:G \to H$ be the quotient map. Then for each epimorphism $\psi:A \twoheadrightarrow \mathbb{Z}$ , we get that $\phi:=\psi \circ \eta \circ \pi: G \twoheadrightarrow \mathbb{Z}$ satisfies \[\thi_{P_k^W}(\psi)=\thi_{P_k}(\phi)=b_k^{(2)}(\ker \phi)\]
\end{remark}

\subsection{A Mayer-Vietoris Type Spectral Sequence}
We will apply the homological version of the following construction of a Mayer-Vietoris type spectral sequence due to Davis and Okun. The application will be similar to that by Fisher, Hughes, Leary in proving Theorem \cite[Theorem 3.12]{FisherHughesLeary2024} 
For a  poset $\poset$, define $\flag(\poset)$ to be the simplicial complex whose simplices are totally ordered, finite, nonempty subsets of $\poset$. Denote by $\min(c)$ the minimum vertex of any simplex $c \in \flag(\poset)$.
If $Y$ is a CW complex, then a \textit{poset of spaces} in $Y$ over $\poset$ is a cover $\mathcal{Y} = \{Y_a\}_{a \in \poset}$ of $Y$ with each $Y_a$ a subcomplex such that 
if $a<b$ then $Y_a \subseteq Y_b$ and $\mathcal{Y}$ is closed under finite, nonempty intersections. 

    Let $R$ be a ring and let $\operatorname{Mod}_R$ denote the category of $R$-modules. A \textit{poset of coefficients} for $\poset$ is a covariant functor $\mathcal{A}: \poset \to \operatorname{Mod}_R$. The functor $\mathcal{A}$ induces a system of coefficients on $\flag(\poset)$ via $c \mapsto \mathcal{A}(\min(c))$ giving a chain complex \[C_j(\flag(\poset);\mathcal{A}):=\bigoplus_{c \in \flag(\poset)^{(j)}} \mathcal{A}(\min(c)),\] where $\flag(\poset)^{(j)}$ is the set of $j$-simplices in $\flag(\poset)$. 

\begin{lemma}\cite[Lemma 2.1]{davis2010cohomologycomputationsartingroups}\label{l:ss}
	Suppose $\cv=\{Y_a\}_{a\in \cp}$ is a poset of spaces for $Y$ over $\poset$.
	There is a Mayer--Vietoris type spectral sequence converging to $H_{\bullet}(Y)$ with $E ^1$-term:
	\[
		E_{i,j}^1= C_i(\flag(\poset); \ch_j(\cv)),
	\]
	and $E^2$-term:
	\[
		E_{i,j}^2= H_i(\flag(\poset); \ch_j(\cv)),
	\]
	where the coefficient system $\ch_j(\cv)$ is given by $\ch_j(\cv)(\gs)=H_j(Y_{\min(\gs)};\mathbb{Q})$.
\end{lemma}

 \begin{remark}
    The poset of coefficients on $\poset$ (i.e. functors $ \poset \to \text{Mod}_{\mathcal{D}_K}$) given by $\sigma \mapsto H_j(X_{\sigma})$ induce this system of coefficients on $\flag(\poset)$.  \\
  
 \end{remark}

\subsection{Geometric Setup and Spectral Sequence}
Let $G=A_L$ be a RAAG of type $\FP_k(\mathbb{Q})$ with $b_k^{(2)}(G)=0$. Then $G$ satisfies the Atiyah conjecture. Let $U= \bigcap_{\phi \in H^1(G;\mathbb{Z})} \ker \phi =[G,G]$ with $H=G/U \cong \mathbb{Z}^{|V(L)|}$. Suppose that $\eta: H \twoheadrightarrow A$ is an epimorphism onto a finite rank free abelian group $A$ and define $W:=\ker\bigl(G\to H\xrightarrow{\eta}A\bigr).$ Then, let $\mathcal{D}_W$ be the division closure of $\mathbb{Q}W$ in the Linnell division ring $\mathcal{D}:=\mathcal{D}(\mathbb{Q}G)$ and $S_W$ be the subring of $\mathcal{D}$ generated by $\mathcal{D}_W$ and $G$ which is isomorphic to the crossed product $\mathcal{D}_W*A$. The aim of this section is to compute $H_k(G;S)$ and more generally $H_k(G;S_W)$ (the former is recovered by taking $A=H, \eta = \operatorname{id}_H$)  using the spectral sequence presented above.  

Let $T_L$ be the Salvetti complex of $A_L$ and $X_L$ be the universal cover of $T_L$. Define $p: \overline{T}_L^W \to T_L$ to be the covering associated to $W$. For each simplex $\sigma$ in $L$, let $T_{\sigma} = \prod_{v \in \sigma} S_{v}^1$ be the associated subtorus of $T_L$. Then $\{T_{\sigma}\}_{\sigma \in L}$ pulls back via $p$ to a cover $\{p^{-1}(T_{\sigma})=:X_{\sigma}\}_{\sigma \in L}$ of $\overline{T}_L^W$. In particular, if $P$ is the face poset of $L$ (which we assume contains $\varnothing$), then $\{X_{\sigma}\}_{\sigma \in P}$ is a poset of spaces covering $\overline{T}_L^W$. \\

The spectral sequence calculation will involve the following basic building blocks: for each simplex $\sigma \in L$, define the $S_W$-module $J_{\sigma}:=\sum_{v \in \sigma} S_W(g_v-1)$ and the subgroup of $G$ given $G_{\sigma}:=\langle g_v \hspace{0.25em} \vert \hspace{0.25em} v \in \sigma \rangle$.

\begin{proposition} \label{spec seq calc}
Define the system of coefficients \[\mathcal{A^W}(\sigma) = \begin{cases} 
S_W/J_{\sigma} & \text{if } W \cap G_{\sigma} =1 \\
0 & \text{otherwise}
\end{cases}\]
Then there is an isomorphism of left $S_W$-modules \[H_k(G;S_W) \cong H_k(\flag(\poset);\mathcal{A}^W)\]
\end{proposition}
\begin{proof}
    By Lemma \ref{l:ss}, we know that there is a spectral sequence \begin{equation}\label{spec seq} E_{p,q}^{2} = H_p(\flag(\poset);\mathcal{A}_q) \implies H_{p+q}(\overline{T}_L;\mathcal{D}_W) \end{equation} where the system of coefficients $\mathcal{A}_q(c)$ is given by $\mathcal{A}_q(c)=H_q(X_{\min c};\mathcal{D}_W)$ for 
 each $c \in \flag(\poset)$. 

Then, as $S_W \cong \mathcal{D}_W \otimes_{\mathbb{Z}W} \mathbb{Z}G$, \[S_W \otimes_{\mathbb{Z}G} C_{\bullet}(X_L) \cong (\mathcal{D}_W \otimes_{\mathbb{Z}W} \mathbb{Z}G) \otimes_{\mathbb{Z}G} C_{\bullet}(X_L) = \mathcal{D}_W \otimes_{\mathbb{Z}W} C_{\bullet}(X_L)\] and taking homology we conclude $H_k(G;S_W) = H_k(\overline{T}_L^W;\mathcal{D}_W)$ giving $H_k(\overline{T}_L^W;\mathcal{D}_W)$ the structure of a $S_W$-module. 

Recall (see \cite{davis2010cohomologycomputationsartingroups}) that the Davis-Okun spectral sequence is constructed by considering the first-quadrant double complex \[D_{p,q} = \bigoplus_{c \in\flag(\poset)^{(p)}} C_q(X_{\min{c}};\mathcal{D}_W)\] which a priori is a complex of $\mathcal{D}_W$-modules. However, as earlier, \[C_{\bullet}(X_{\sigma};\mathcal{D}_W) \cong \mathcal{D}_W \otimes_{\mathbb{Z}W} C_{\bullet}(\tilde{X_{\sigma}})  \cong S_W \otimes_{\mathbb{Z}G} C_{\bullet}(\tilde{X_{\sigma}})\] with $\tilde{X}_{\sigma}=q^{-1}(T_{\sigma})$ where $q:X_L \to T_L$ is the universal covering map. This means that $D_{\bullet,\bullet}$ is in fact a double-complex of $S_W$-modules. Moreover, the vertical and horizontal differentials in the above double complex are $S_W$-linear and hence the resulting spectral sequence converges to $H_{p+q}(\overline{T_L}^W;\mathcal{D}_W)$ as a spectral-sequence of $S_W$-modules.  

Next, we claim that for each simplex $\sigma \in L$, 
\begin{equation} \label{prelim} H_q(p^{-1}(T_{\sigma});\mathcal{D}_W) = \begin{cases}
    S_W/J_{\sigma} & \text{if } q=0 \text{ and } W \cap G_{\sigma} = 1 \\
    0 & \text{otherwise}
\end{cases} \end{equation}
Indeed, if $W \cap G_{\sigma} \neq 1$, this is a non-trivial free abelian group so its $\mathcal{D}_W$-homology vanishes, and hence so does that of $p^{-1}(T_{\sigma})$. If $W \cap G_{\sigma}=1$, then all components of $p^{-1}(T_{\sigma})$ are contractible and thus its homology concentrates in degree zero which can be calculated to be as above. 

Notice that the maps associated to inclusions $\sigma \subseteq \tau$ are induced by the quotient maps $S_W/J_{\sigma} \twoheadrightarrow S_W/J_{\tau}$ which are $S_W$-linear. In particular, the identifications in (\ref{prelim}) are natural with respect to inclusions of faces. Therefore we have an isomorphism of functors $\mathcal{A}_0 \cong \mathcal{A}^W$, and the conclusion follows. 
\end{proof}

\subsection{Posets of Coefficients and One-Dimensional Shadows}
Now, we are ready to prove Theorem \ref{l2 betti}. We will do this by considering the family of epimorphisms $\eta:H \twoheadrightarrow A=\mathbb{Z}$, i.e. the one-dimensional shadows of the polytope. This will allow us to recover all twisted $L^2$-Betti numbers of $G$ and thus the symmetrisation $\frac{1}{2}\left[P_k+\overline{P_k}\right]$.  

Let $\phi:G \twoheadrightarrow \mathbb{Z}$ be an epimorphism. Then there exists an epimorphism $\eta: H \twoheadrightarrow \mathbb{Z}$ such that $\phi = \eta \circ \pi$ where $\pi:G \twoheadrightarrow H$ is the abelianisation map. Hence $W:=\ker(G\to H\xrightarrow{\eta}\mathbb{Z}) = \ker \phi$ which we shall call $K$ henceforth. We now work to understand the system of coefficients $\mathcal{A}^W$ and the homology of $\overline{T}_L^K$ with these coefficients. We can see that $K \cap G_{\sigma}=1$ if and only if $\sigma = \varnothing$ or $\sigma=\{v\}$ for some $v \in V(L)$ with $\phi(g_v)\neq 0$. Thus, \[\mathcal{A}^K(\sigma) = \begin{cases} S_K & \text{if } \sigma = \varnothing \\ 
S_K/S_K(g_v-1) & \text{if } \sigma = \{v\}  \\
0 & \text{otherwise}. \end{cases}\]

Now, define a poset of coefficients $\mathcal{B}:\poset \to \text{Mod}_{S_K}$ via 
 \begin{equation}\label{B} \mathcal{B}({\sigma})=\begin{cases}
    
    S_K/S_K(g_v-1) & \text{if } \sigma = \{v\}, \\[4pt]
    0 & \text{otherwise}
\end{cases} \end{equation}

 Now, the objectwise inclusion $\iota_{\sigma}: \mathcal{B}(\sigma) \hookrightarrow \mathcal{A}^K(\sigma)$ gives a natural transformation $\iota: \mathcal{B} \Rightarrow \mathcal{A}^K$ as the following diagram commutes for all $\sigma \leq \tau$ in $\poset$
\[
\begin{tikzcd}
\mathcal{B}(\sigma) \arrow[r] \arrow[d, "\iota_\sigma"']
& \mathcal{B}(\tau) \arrow[d, "\iota_\tau"] \\
\mathcal{A}^K(\sigma) \arrow[r]
& \mathcal{A}^K(\tau)
\end{tikzcd}
\]

 We may then form the objectwise quotient, $\mathcal{C}: \poset \to \text{Mod}_{S_K}$ via \begin{equation} \label{C} C(\sigma) = \mathcal{A}_0(\sigma)/\mathcal{B}(\sigma) = \begin{cases}
        S_K & \text{if } \sigma= \varnothing \\[4pt]
    0 & \text{otherwise}
\end{cases} \end{equation}

 This then induces a short exact sequence in $\text{Fun}(\poset,\text{Mod}_{S_K})$ given by \[0 \to \mathcal{B} \to \mathcal{A}^K \to \mathcal{C} \to 0\]  Applying the exact functor \[C_{\bullet}(\flag(\poset);-):\text{Fun}(\poset,\text{Mod}_{S_K}) \to \text{Ch}(\text{Mod}_{S_K}) \] where \[C_n(\flag(\poset);\mathcal{F})=\bigoplus_{\sigma \in \poset} \mathcal{F}(\min(\sigma)) \text{ for all } n \geq 0\]  gives a short exact sequence of chain complexes \[0 \to C_{\bullet}(\flag(\poset);\mathcal{B}) \to C_{\bullet}(\flag(\poset);\mathcal{A}^K) \to C_{\bullet}(\flag(\poset);\mathcal{C})\to 0\]
This induces a long exact sequence 
\begin{equation}
\begin{aligned}
\cdots \longrightarrow\;&
H_{p+1}(\poset;\mathcal{B})
\longrightarrow
H_{p+1}(\poset;\mathcal{A}^K)
\longrightarrow
H_{p+1}(\poset;\mathcal{C})
\\
&\xrightarrow{\;\partial\;}
H_{p}(\poset;\mathcal{B})
\longrightarrow
H_{p}(\poset;\mathcal{A}^K)
\longrightarrow
H_{p}(\poset;\mathcal{C})
\longrightarrow \cdots
\end{aligned}
\label{LES}
\end{equation}
where $H_n(\poset;\mathcal{F}):=H_n(\flag(\poset);\mathcal{F})$.
\medskip
\begin{lemma}\label{auxiliary} For all $k \geq 0$,
    \begin{enumerate}[label=(\roman*)]
    \item \[H_k(\flag(\poset);\mathcal{B})=\bigoplus_{v \in V(L)} (S_K/S_K(g_v-1)) \otimes_{\mathbb{Q}} \tilde{H}_{k-1}(\operatorname{Lk}_L(v))\]
    \item \[H_k(\flag(\poset);\mathcal{C})= S_K \otimes_{\mathbb{Q}} \tilde{H}_{k-1}(L;\mathbb{Q})\] 
    \end{enumerate}
\end{lemma}
\begin{proof}

\medskip
We begin with (i). Let $M_v:=S_K/S_K(g_v-1)$ for each $v \in V(L)$. \\
Then by (\ref{B}),
\[C_k(\flag(\poset);\mathcal{B}) = \bigoplus_{v \in V(L)} \bigoplus_{\{v\} < \sigma_1 < \cdots < \sigma_k} M_v\] On the other hand, a basis for the relative chain group \[C_k(\flag(\poset_{\geq \{v\}}),\flag(\poset_{> \{v\}});M_v)\] consists of $k$-simplices of $\flag(\poset_{ \geq \{v\}})$ which are not simplices of $\flag(\poset_{> \{v\}})$ and therefore \[C_k(\flag(\poset_{\geq \{v\}}),\flag(\poset_{> \{v\}});M_v) = \bigoplus_{\{v\}<\sigma_1<\cdots<\sigma_k} M_v\] and thus there is an identification of graded $S_K$-modules \[C_{\bullet}(\flag(\poset);\mathcal{B}) \cong \bigoplus_{v \in V(L)} C_{\bullet}(\flag(\poset_{\geq \{v\}}),\flag(\poset_{> \{v\}});M)\]
which respects boundary maps. This is therefore an isomorphism of chain complexes of $\mathcal{D}_K$-modules. Taking homology gives 
\begin{equation} \label{step 1}
    H_k(\flag(\poset);\mathcal{B}) \cong \bigoplus_{v \in V(L)} H_k(\flag(\poset_{ \geq \{v\}}),\flag(\poset_{> \{v\}});M_v)
\end{equation} Then $\flag(\poset_{\geq v\}})=\text{Cone}(\flag(\poset_{> \{v\}}))$ is the cone on $\flag(\poset_{> \{v\}})$ with cone point $\{v\}$
 and thus $\flag(\poset_{\geq \{ v\}})$ is contractible. The reduced long exact sequence associated to the pair $(\flag(\poset_{ \geq \{v\}}),\flag(\poset_{> \{v\}}))$  implies that \begin{equation}\label{step 2}
 H_k(\flag(\poset_{\geq \{v\}}),\flag(\poset_{>\{v\}});M_v) \cong \tilde{H}_{k-1}(\flag(\poset_{>\{v\}});M_v) \end{equation}
 There is an isomorphism of posets \[\poset_{>\{v\}} \to \{\text{non-empty faces of } \operatorname{Lk}_L(v) \} \text{ given by } \sigma \to \sigma \backslash \{v\}\] 
 This induces a isomorphism of simplicial complexes \[\flag(\poset_{>\{v\}}) \cong \operatorname{sd}(\operatorname{Lk}_L(v))\] where $\operatorname{sd}(\operatorname{Lk}_L(v))$ is the barycentric subdivision of the link of $v$ in $L$. As $\operatorname{sd}(\operatorname{Lk}_L(v))$ and $\operatorname{Lk}_L(v)$ have the same homotopy type, we conclude by (\ref{step 1}) and (\ref{step 2}), \[H_k(\flag(\poset);\mathcal{B}) = \bigoplus_{v \in V(L)} M_v \otimes_{\mathbb{Q}} \tilde{H}_{k-1}(\operatorname{Lk}_L(v))\]
\medskip
 Next we prove (ii). We have by (\ref{C}), \[C_k(\flag(\poset);\mathcal{C}) = \bigoplus_{\sigma_0 < \cdots < \sigma_k} \mathcal{C}(\sigma_0) = \bigoplus_{\varnothing = \sigma_0 < \cdots < \sigma_k} S_K\]
As above \[C_k(\flag(\poset),\flag(\poset_{> \varnothing});S_K) = \bigoplus_{\varnothing = \sigma_0 < \cdots < \sigma_k} S_K\] as well. There is then an isomorphism of chain complexes of $\mathcal{D}_K$-modules \[C_{\bullet}(\flag(\poset);\mathcal{C}) \cong C_{\bullet}(\flag(\poset),\flag(\poset_{> \varnothing});S_K)\] 
Taking homology gives

\begin{equation} \label{hom C}
    H_k(\flag(\poset);\mathcal{C}) \cong  H_k(\flag(\poset),\flag(\poset_{> \varnothing});S_K)
\end{equation}
 On the other hand, $\flag(\poset)=\text{Cone}(\flag(\poset_{>\varnothing}))$ is the cone on $\flag(\poset_{>\varnothing})$ with cone point $\varnothing$ and thus $\flag(\poset)$ is contractible. The reduced long exact sequence associated to the pair $(\flag(\poset),\flag(\poset_{> \varnothing}))$ implies that \[H_k(\flag(\poset),\flag(\poset_{> \varnothing}); S_K) \cong \tilde{H}_{k-1}(\flag(\poset_{> \varnothing});S_K)\]

 We may also identify $\flag(\poset_{> \varnothing})$ with $\operatorname{sd}(L)$, the face poset of the barycentric subdivision of $L$. Combining this with (\ref{hom C}),  \[H_k(\flag(\poset);\mathcal{C}) \cong \tilde{H}_{k-1}(\operatorname{sd}(L);S_K) \cong S_K \otimes_{\mathbb{Q}} \tilde{H}_{k-1}(L;\mathbb{Q}) \] as desired.

\end{proof}
\begin{proposition} \label{1 dim}
    Let $A_L$ be a right-angled Artin group defined by the flag complex $L$ such that $b_k^{(2)}(A_L)=b^{(2)}_{k+1}(A_L)=0$ for some $k \geq 0$. Then \[H_k(\flag(\poset);\mathcal{A}^K) \cong \bigoplus_{v \in V(L)} (S_K/S_K(g_v-1)) \otimes_{\mathbb{Q}} \tilde{H}_{k-1}(\operatorname{Lk}_L(v))\]
    and therefore \[[N_k^K]=\sum_{v \in V(L)} \tilde{b}_{k-1}(\operatorname{Lk}_L(v))[S_K/S_K(g_v-1)]\] in $K_0(\mathcal{T}_{S_K})$. 
\end{proposition}
\begin{proof}
By Theorem \ref{thm_l2_RAAGs}, $\tilde{b}_{k}(L)=\tilde{b}_{k-1}(L)=0$ and thus $\tilde{H}_{k}(L;\mathbb{Q})=\tilde{H}_{k-1}(L;\mathbb{Q})=0$. Then by (ii) in Lemma \ref{auxiliary} and the long exact sequence (\ref{LES}), we conclude that $H_k(\flag(\poset);\mathcal{A}^K)\cong H_k(\flag(\poset);\mathcal{B})$ which gives the desired isomorphism of $S_K$-modules using (i) of Lemma \ref{auxiliary}. To make sense of the second statement we need to first show that $S_K/S_K(g_v-1) \in K_0(\mathcal{T}_{S_K})$. Consider the short exact sequence of $S_K$-modules \[0 \to S_K(g_v-1) \to S_K \to S_K/S_K(g_v-1) \to 0\] then applying $  \mathcal{D} \otimes_{S_k} - $ gives rise to right-exact sequence \[\mathcal{D}(g_v-1) \to \mathcal{D} \to \mathcal{D} \otimes_{S_K} (S_K/S_K(g_v-1)) \to 0\] with $\mathcal{D}(g_v-1) \to \mathcal{D}$ an isomorphism, so $S_K/S_K(g_v-1) \in \mathcal{T}_{S_K}$. Finally, $\tilde{H}_{k-1}(\operatorname{Lk}_L(v))$ is a $\mathbb{Q}$-vector space. Therefore, in $K_0(\mathcal{T}_{S_K})$, \[\tilde{b}_{k-1}(\operatorname{Lk}_L(v))[S_K/S_K(g_v-1)]= \left[\tilde{H}_{k-1}(\operatorname{Lk}_L(v)) \otimes_{\mathbb{Q}} \left(S_K/S_K(g_v-1)\right)\right]\] proving the sought after equality in $K_0(\mathcal{T}_{S_K})$. 
\end{proof}
\medskip
We are now ready to calculate twisted $L^2$-Betti numbers.
\begin{proof}[Proof of Theorem \ref{l2 betti}]
The boundary map $\partial: K_1(\mathcal{D}_G) \to K_0(\mathcal{T}_{S_k})$ was used to define $P_K([N_k^K])$ for $N_k^K \in \mathcal{T}_{S_K}$. We can see that \[\partial([g_v-1]) = [S_K/S_K(g_v-1)]\] by considering $\alpha: S_K \to S_K, x \mapsto x(g_v-1)$ in \cite[Exercise V.5.1]{Weibel2013}. Moreover, $P_K([g_v-1])=[0,|\phi(g_v)|]$ in $\mathfrak{P}_T(A)$. Then,

\[
\begin{aligned}
P_k^K = P_K([N_K^k]) 
&= P_K\left(
\sum_{v \in V(L)}
\tilde{b}_{k-1}(\operatorname{Lk}_L(v))
[S_K/S_K(g_v-1)]
\right) \\
&= \sum_{v \in V(L)}
\tilde{b}_{k-1}(\operatorname{Lk}_L(v))
[0,|\phi(g_v)|].
\end{aligned}
\] in $\mathfrak{P}_T(A)$. 
Considering $\psi=\operatorname{id}_A$ and recalling Remark \ref{shadow thickness}, we conclude that \[b_k^{(2)}(\ker \phi) = \thi_{P_k^K}(\operatorname{id}_A) = \sum_{v \in V(L)} \tilde{b}_{k-1}(\operatorname{Lk}_L(v))|\phi(g_v)|\] as desired. 
\end{proof}

\begin{remark}
A more down to earth approach is to notice that we have by above, as $\mathcal{D}_K$-modules,

\[
\begin{aligned}
H_k(\overline{T}_L^K;\mathcal{D}_K)
&\cong \bigoplus_{v \in V(L)}
(S_K/S_K(g_v-1)) \otimes_{\mathbb{Q}}
\tilde{H}_{k-1}(\operatorname{Lk}_L(v)) \\
&\cong \bigoplus_{v \in V(L)}
\mathcal{D}_K^{|\phi(v)|} \otimes_{\mathbb{Q}}
\tilde{H}_{k-1}(\operatorname{Lk}_L(v)).
\end{aligned}.\]

Comparing $\operatorname{rank}_{\mathcal{D}_K}$ of both sides and using Theorem \ref{lueck} allows us to calculate $b_k^{(2)}(K)$.
\end{remark}

\subsection{The Full Polytope}
We now go a step further and compute $P_k$. 
The following lemma will be crucial in simplifying the system of coefficients that arises from Proposition \ref{spec seq calc} in this case. 

\begin{lemma}\label{K_0-vanishing}
Let $R$ be a left Noetherian Ore domain and $\alpha \in \operatorname{Aut}(R)$, and suppose that $S = R[t^{\pm 1};\alpha]$ is an Ore domain. Let $\mathcal{D}=\operatorname{Ore}(S)$ and $\mathcal{T}_S$ be the category of finitely generated $S$-modules $N$ such that $\mathcal{D} \otimes_{S} N = 0$. Suppose that $M$ is a left $S$-module that is finitely generated over $R$ and $M \in \mathcal{T}_R$. Then $M \in \mathcal{T}_S$ and $[M]=0$ in $K_0(\mathcal{T}_S)$. 

\end{lemma}
\begin{proof}
Let $N=S \otimes_R M$. Since $M$ is finitely generated over $R$, $N$ is finitely generated over $S$. Then \[\mathcal{D} \otimes_S N = \mathcal{D} \otimes_{R} M \cong \mathcal{D} \otimes_{\operatorname{Ore}(R)} (\operatorname{Ore}(R) \otimes_R M)=0\] as $M \in \mathcal{T}_R$ and thus $N \in \mathcal{T}_S$. 

Define $S$-linear maps $\theta:N \to N$ given by $s \otimes m \mapsto st \otimes t^{-1}m$, and $\mu:N \to M$ defined via $s \otimes m \mapsto sm$. We claim now that 
\[0 \longrightarrow N \xrightarrow{\theta-\mathrm{id}} N \xrightarrow{\mu} M \longrightarrow 0\] is a short exact sequence which then implies that 
 $M \in \mathcal{T}_S$ with $[M]=0$ in $K_0(\mathcal{T}_S)$. 

To see this, firstly notice that $S = \bigoplus_{n \in \mathbb{Z}} t^nR$. Hence \[\Phi: \bigoplus_{n \in \mathbb{Z}} M \to S \otimes_{R} M, (m_n) \mapsto \sum_{n} t^n \otimes t^{-n}m_n\] is an $R$-module isomorphism. Under $\Phi$, the maps $\theta$ and $\mu$ are identified with the maps $\sigma((m_n)_n)=(m_{n-1})_n$ and $\varepsilon((m_n)_n)=\sum_n m_n$, respectively. Thus the sequence of interest becomes \[
0 \longrightarrow \bigoplus_{n\in\mathbb{Z}} M
\xrightarrow{\sigma-\mathrm{id}}
\bigoplus_{n\in\mathbb{Z}} M
\xrightarrow{\varepsilon} M
\longrightarrow 0.
\]
which is exact, as desired. 

\end{proof}

\medskip We are now ready to complete the calculation of $H_k(G;S)$ in $\mathcal{T}_S$ and thereby compute $P_k$. 

\begin{proof}[Proof of Theorem \ref{JZKSP polytopes}] 
By Proposition \ref{spec seq calc}, we have that $H_k(G;S) \cong H_k(\flag(\poset);\mathcal{A}^U)$ where $\mathcal{A}^U$ is the system of coefficients given by \[\mathcal{A}^U(\sigma) = \begin{cases}
    S/J_{\sigma} & \text{if } U \cap G_{\sigma}=1 \\
    0 & \text{otherwise}.
\end{cases}\] and $M_{\sigma} = S/J_{\sigma}$ is such that $J_{\sigma} = \sum_{v \in \sigma} S(g_v-1)$. 

Define a quotient poset of coefficients
\[\overline{\mathcal{A}^U}(\sigma)=\begin{cases}
    S & \sigma = \varnothing, \\
    S/S(g_v-1) & \sigma = \{v\}, \\
    0 & \text{otherwise.}
\end{cases}\]
Then there exists a short exact sequence of posets of coefficients, \[0 \to \mathcal{B} \to \mathcal{A}^U \to \overline{\mathcal{A}^U} \to 0\] where $\mathcal{B}$ is the system of coefficients given by  
\[\mathcal{B}(\sigma) = \begin{cases}
    M_{\sigma} & \text{if } |\sigma| \geq 2\\
    0 & \text{otherwise }
\end{cases}\]

Fix a vertex $v_0 \in V(L)$. Consider \[H_0 = \langle \pi(g_v)-\pi(g_{v_0}) : v \in V(L) \backslash \{v_0\} \rangle \leq H\] where $\pi: G \to H$ is the  abelianisation map, and $R = \mathcal{D}_U *H_0$ which is a left Noetherian Ore domain. Since $H_0 = \ker (H \to \mathbb{Z}, \pi(g_v) \to 1)$, we have for each vertex $v \in V(L)$ that $H = H_0 \oplus \mathbb{Z}\pi(g_v)$ and thus $S = R[g_v^{\pm 1}; \alpha_v]$ where $\alpha_v \in \operatorname{Aut}(R)$ is given by conjugation by $g_v$. 

We claim that each $M_{\sigma}$ such that $|\sigma| \geq 2$ is finitely generated and torsion over $R$. Choose distinct $v,w \in \sigma$ and set $e_{\sigma} = 1+J_{\sigma}$. Since $g_ve_{\sigma} = e_{\sigma}$, we conclude $M_{\sigma} = Re_{\sigma}$. Moreover, \[(g_vg_w^{-1}-1)e_{\sigma}=0.\]
Hence $\operatorname{Ore}(R) \otimes_R M_{\sigma}=0$, proving the claim. 

Each chain module $C_i(\flag(\poset),\mathcal{B})$ is therefore finitely generated and torsion over $R$. Since $R$ is left Noetherian and Ore localisation is exact, the same holds for all $R$-subquotients of the chain modules. Thus Lemma \ref{K_0-vanishing}, and the long exact sequence in homology induced by the earlier short exact sequence implies that
\[\left[H_k\left(\flag(\poset);\mathcal{A}^U\right)\right]= \left[H_k\left(\flag(\poset);\overline{\mathcal{A}^U}\right)\right] = \sum_{v \in V(L)} \tilde{b}_{k-1}(\operatorname{Lk}_L(v))[S/S(g_v-1)]\] in $K_0(\mathcal{T}_S)$ by the same calculation as earlier.

\end{proof}

\subsection{Explicit Examples} \label{explicit examples} We first give the claimed counter-example to the result in \cite{FisherHughesLeary2024}   assuming only that $\ker \phi$ is of type $\FP_n(\mathbb{Q})$. 

\begin{example} \label{FHL counter}
    Let $L$ be a 4-cycle with vertices $a,b,c,d$ and $\phi:A_L \to \mathbb{Z}$ be given by sending $a,b,c,d \mapsto 1$. Then $L$ is connected and thus $\ker \phi$ is finitely generated by \cite{BestvinaBrady1997} and it is of type $\FP_1(\mathbb{Q})$. However, we have by \cite[Theorem 1]{dicks2012presentationssubgroupsartingroups} that $\{a^{-1}b,b^{-1}c,c^{-1}d,d^{-1}a\}$ generate $\ker \phi$ and thus  \[b_1^{(2)}(\ker \phi) \leq 4-1=3  \neq 4 = \sum_{v \in V(L)} |\phi(v)|\tilde{b}_0(\operatorname{Lk}_L(v))\] as the first $L^2$-Betti number is bounded above by one less than the minimal number of generators. In fact, one can show with a bit more work that $b_1^{(2)}(\ker \phi)=0$.
\end{example}

We now give an example of a RAAG such that the hypothesis in Theorem \cite[Theorem 3.12]{FisherHughesLeary2024} does not hold whereas that in Theorem \ref{l2 betti} does. 
\begin{example}
    Let $L$ be a path of length $2$ such that \[A_L = \langle a,b,c \hspace{0.25em} \vert \hspace{0.25em} [a,b]=[b,c]=1\rangle\] Then $L$ is contractible and thus by Theorem \ref{thm_l2_RAAGs}, we have that $A_L$ is $L^2$-acyclic. Thus the formula \[b_k^{(2)}(\ker \phi)=\sum_{v \in V(L)} |\phi(v)|\tilde{b}_{k-1}(\operatorname{Lk}_L(v))
    \] holds for all $k \geq 0$ and all epimorphisms $\phi: A_L \to \mathbb{Z}$. On the other hand, if we consider the character $\phi: A_L \to \mathbb{Z}$ sending $a$ to $1$ and $b,c$ to $0$. Then $\ker \phi \cong F_{\infty} \times \mathbb{Z}$ which is not finitely generated. Therefore, $\ker \phi$ is not of type $\FP_n(\mathbb{Q})$ for any $n \geq 1$. Thus this case is not covered by Theorem \cite[Theorem 3.12]{FisherHughesLeary2024}
\end{example}

Now, a natural question to ask is whether it suffices to assume that $b_k^{(2)}(A_L)=0$ to conclude that \[b_k^{(2)}(\ker \phi) = \sum_{v \in V(L)} |\phi(v)|\tilde{b}_{k-1}(\operatorname{Lk}_L(v))\] for all homomorphisms $\phi: A_L \to \mathbb{Z}$. The answer to this is negative as can be seen in the next example. This means that Theorem \ref{l2 betti} is best possible in the sense that we require vanishing of $L^2$-Betti numbers in degrees $k$ and $k+1$. 

\begin{example}
    Let $L$ be a four-cycle with vertices $a,b,c,d$ in clockwise order. Then $b_1^{(2)}(A_L) = \tilde{b}_0(L) = 0$ and $b_2^{(2)}(A_L)=\tilde{b}_1(L)=1$. Let $\phi: A_L \to \mathbb{Z}$ be the character taking $a$ to $1$ and $b,c,d$ to $0$. Then \[\sum_{v \in V(L)} |\phi(v)|\tilde{b}_0(\operatorname{Lk}_L(v)) = |\phi(a)|\tilde{b}_0(\operatorname{Lk}_L(a)) = 1\] on the other hand \[
K = \ker\left(\langle a,c\rangle \to \mathbb{Z},
 a\mapsto 1, c\mapsto 0\right)\times F_2.
\] such that $b_1^{(2)}(K) = b_1^{(2)}(F_{\infty} \times F_2) = 0$ by $L^2$-Kunneth formula \cite[Theorem~6.54(5)]{Luck2002} and as $b_0^{(2)}(F_{\infty})=b_0^{(2)}(F_2)=0$. This in particular means that the formula in Theorem \ref{l2 betti} does not hold for $p=1$ even though $b_1^{(2)}(A_L)=0$. 
\end{example}

\begin{remark}
    Similarly, merely assuming that $b_{k+1}^{(2)}(A_L)=0$ is also not enough. An example can be constructed by taking $k=1$ and $L$ to be the flag complex with two disconnected vertices $v_1$ and $v_2$. Then, taking a non-trivial homomorphism $\phi: F_2 \to \mathbb{Z}$, the claimed formula is false at level $k=1$ as  \[b_1^{(2)}(\ker \phi)=\infty \neq 0 = \sum_{i=1}^{2} |\phi(v_i)|\tilde{b}_0(\operatorname{Lk}_L(v_i))\]
\end{remark}

\bibliographystyle{amsalpha}\bibliography{references}

@article{BestvinaBrady1997,
  author  = {Bestvina, Mladen and Brady, Noel},
  title   = {Morse theory and finiteness properties of groups},
  journal = {Invent. Math.},
  volume  = {129},
  number  = {3},
  pages   = {445--470},
  year    = {1997},
  doi     = {10.1007/s002220050168}
}

@article{Bieri1987,
  author  = {Bieri, Robert and Neumann, Walter D. and Strebel, Ralph},
  title   = {A geometric invariant of discrete groups},
  journal = {Inventiones Mathematicae},
  volume  = {90},
  number  = {3},
  pages   = {451--477},
  year    = {1987},
  doi     = {10.1007/BF01389175}
}

@article{Cashen_2016,
  author  = {Cashen, Christopher H. and Levitt, Gilbert},
  title   = {Mapping tori of free group automorphisms, and the
             {Bieri--Neumann--Strebel} invariant of graphs of groups},
  journal = {Journal of Group Theory},
  volume  = {19},
  number  = {2},
  pages   = {191--216},
  year    = {2016},
  doi     = {10.1515/jgth-2015-0038}
}

@incollection{CharneyDavis1995,
  author    = {Charney, Ruth and Davis, Michael},
  title     = {Finite {$K(\pi,1)$}'s for {Artin} groups},
  booktitle = {Prospects in Topology},
  editor    = {Quinn, Frank},
  series    = {Annals of Mathematics Studies},
  volume    = {138},
  pages     = {110--124},
  publisher = {Princeton University Press},
  address   = {Princeton, NJ},
  year      = {1995}
}

@book{Cohn1977,
  author    = {Cohn, Paul Moritz},
  title     = {Skew field constructions},
  series    = {London Mathematical Society Lecture Note Series},
  volume    = {27},
  publisher = {Cambridge University Press},
  year      = {1977}
}

@article{DavisLeary2003,
  author  = {Davis, M. W. and Leary, I. J.},
  title   = {The {$l^2$}-cohomology of {Artin} groups},
  journal = {J. London Math. Soc. (2)},
  volume  = {68},
  number  = {2},
  pages   = {493--510},
  year    = {2003},
  doi     = {10.1112/S0024610703004381}
}

@article{FisherHughesLeary2024,
  author  = {Fisher, Sam P. and Hughes, Sam and Leary, Ian J.},
  title   = {Homological growth of {Artin} kernels in positive characteristic},
  journal = {Math. Ann.},
  volume  = {389},
  number  = {1},
  pages   = {819--843},
  year    = {2024},
  doi     = {10.1007/s00208-023-02663-1}
}

@incollection{FriedlLuckTillmann2019,
  author    = {Friedl, Stefan and L{\"u}ck, Wolfgang and Tillmann, Stephan},
  title     = {Groups and polytopes},
  booktitle = {Breadth in contemporary topology},
  series    = {Proc. Sympos. Pure Math.},
  volume    = {102},
  pages     = {57--77},
  publisher = {Amer. Math. Soc.},
  address   = {Providence, RI},
  year      = {2019},
  doi       = {10.1090/pspum/102/05}
}

@article{FriedlLueck2017,
  author  = {Friedl, Stefan and L{\"u}ck, Wolfgang},
  title   = {Universal {$L^2$}-torsion, polytopes and applications to 3-manifolds},
  journal = {Proc. Lond. Math. Soc. (3)},
  volume  = {114},
  number  = {6},
  pages   = {1114--1151},
  year    = {2017},
  doi     = {10.1112/plms.12035}
}

@phdthesis{Funke2018,
  author = {Funke, Florian},
  title  = {The {$L^2$}-torsion polytope of groups and the integral polytope group},
  school = {Rheinische Friedrich-Wilhelms-Universit{\"a}t Bonn},
  year   = {2018},
  month  = jan,
  url    = {https://hdl.handle.net/20.500.11811/7496}
}

@article{JaikinZapirainLopezAlvarez2020,
  author  = {Jaikin-Zapirain, Andrei and L{\'o}pez-{\'A}lvarez, Diego},
  title   = {The strong {Atiyah} and {L{\"u}ck} approximation conjectures
             for one-relator groups},
  journal = {Math. Ann.},
  volume  = {376},
  number  = {3--4},
  pages   = {1741--1793},
  year    = {2020},
  doi     = {10.1007/s00208-019-01926-0}
}

@article{Kielak2020,
  author  = {Kielak, Dawid},
  title   = {The {Bieri--Neumann--Strebel} invariants via {Newton} polytopes},
  journal = {Invent. Math.},
  volume  = {219},
  number  = {3},
  pages   = {1009--1068},
  year    = {2020},
  doi     = {10.1007/s00222-019-00919-9}
}

@article{Linnell1993,
  author  = {Linnell, Peter A.},
  title   = {Division rings and group von {Neumann} algebras},
  journal = {Forum Math.},
  volume  = {5},
  number  = {6},
  pages   = {561--576},
  year    = {1993},
  doi     = {10.1515/form.1993.5.561}
}

@book{Luck2002,
  author    = {L{\"u}ck, Wolfgang},
  title     = {{$L^2$}-invariants: theory and applications to geometry and {$K$}-theory},
  series    = {Ergebnisse der Mathematik und ihrer Grenzgebiete. 3. Folge},
  volume    = {44},
  publisher = {Springer-Verlag},
  address   = {Berlin, Heidelberg},
  year      = {2002},
  isbn      = {978-3-662-04687-6},
  doi       = {10.1007/978-3-662-04687-6}
}

@book{Luck2013,
  author    = {L{\"u}ck, Wolfgang},
  title     = {{$L^2$}-invariants: theory and applications to geometry and {$K$}-theory},
  series    = {Ergebnisse der Mathematik und ihrer Grenzgebiete. 3. Folge.
               A Series of Modern Surveys in Mathematics},
  volume    = {44},
  publisher = {Springer},
  address   = {Berlin, Heidelberg},
  year      = {2013},
  isbn      = {978-3-662-04687-6},
  doi       = {10.1007/978-3-662-04687-6}
}

@book{Lueck2002,
  author    = {L{\"u}ck, Wolfgang},
  title     = {{$L^2$}-invariants: theory and applications to geometry and {$K$}-theory},
  series    = {Ergebnisse der Mathematik und ihrer Grenzgebiete. 3. Folge.
               A Series of Modern Surveys in Mathematics},
  volume    = {44},
  publisher = {Springer-Verlag},
  address   = {Berlin},
  year      = {2002},
  pages     = {xvi+595},
  isbn      = {3-540-43566-2},
  doi       = {10.1007/978-3-662-04687-6}
}

@incollection{Quillen1973,
  author    = {Quillen, Daniel},
  title     = {Higher algebraic {K}-theory {I}},
  booktitle = {Algebraic {K}-Theory I: Higher {K}-Theories},
  editor    = {Bass, H.},
  series    = {Lecture Notes in Mathematics},
  volume    = {341},
  pages     = {85--147},
  publisher = {Springer},
  year      = {1973},
  doi       = {10.1007/BFb0067053}
}

@book{Serre2003,
  author    = {Serre, Jean-Pierre},
  title     = {Trees},
  series    = {Springer Monographs in Mathematics},
  note      = {Translated from the French original by John Stillwell.
               Corrected 2nd printing of the 1980 English translation},
  publisher = {Springer-Verlag},
  address   = {Berlin},
  year      = {2003},
  pages     = {x+142},
  isbn      = {3-540-44237-5}
}

@article{Thurston1986,
  author  = {Thurston, William P.},
  title   = {A norm for the homology of {$3$}-manifolds},
  journal = {Mem. Amer. Math. Soc.},
  volume  = {59},
  number  = {339},
  pages   = {i--vi and 99--130},
  year    = {1986}
}

@book{Weibel2013,
  author    = {Weibel, Charles A.},
  title     = {The {K}-book: An introduction to algebraic {K}-theory},
  series    = {Graduate Studies in Mathematics},
  volume    = {145},
  publisher = {American Mathematical Society},
  address   = {Providence, RI},
  year      = {2013}
}

@misc{davis2010cohomologycomputationsartingroups,
  author        = {Davis, Michael W. and Okun, Boris},
  title         = {Cohomology computations for {Artin} groups,
                   {Bestvina--Brady} groups, and graph products},
  year          = {2010},
  eprint        = {1002.2564},
  archivePrefix = {arXiv},
  primaryClass  = {math.GR},
  url           = {https://arxiv.org/abs/1002.2564}
}

@misc{dicks2012presentationssubgroupsartingroups,
  author        = {Dicks, Warren and Leary, Ian J.},
  title         = {Presentations for subgroups of {Artin} groups},
  year          = {2012},
  eprint        = {1210.6585},
  archivePrefix = {arXiv},
  primaryClass  = {math.GR},
  url           = {https://arxiv.org/abs/1210.6585}
}

@misc{jaikinzapirain2026thurstonnormpolytopessplitting,
  author        = {Jaikin-Zapirain, Andrei and Kudlinska, Monika and
                   S{\'a}nchez-Peralta, Pablo},
  title         = {{Thurston} norm, polytopes and splitting complexity},
  year          = {2026},
  eprint        = {2606.31774},
  archivePrefix = {arXiv},
  primaryClass  = {math.GR},
  url           = {https://arxiv.org/abs/2606.31774}
}

@misc{kudlinska2026thurstonnormcoherentrightangled,
  author        = {Kudlinska, Monika},
  title         = {{Thurston} norm for coherent right-angled {Artin} groups
                   via {$L^2$}-invariants},
  year          = {2026},
  eprint        = {2411.02516},
  archivePrefix = {arXiv},
  primaryClass  = {math.GR},
  url           = {https://arxiv.org/abs/2411.02516}
}

@incollection{stallings1962fibering,
  author    = {Stallings, John R.},
  title     = {On fibering certain {3}-manifolds},
  booktitle = {Topology of 3-Manifolds and Related Topics},
  editor    = {Fort, Jr., M. K.},
  pages     = {95--100},
  publisher = {Prentice-Hall},
  address   = {Englewood Cliffs, NJ},
  year      = {1962}
}

@article{waldhausen1978,
  author  = {Waldhausen, Friedhelm},
  title   = {Algebraic {$K$}-theory of generalized free products. {Part 2}},
  journal = {Annals of Mathematics},
  series  = {Second Series},
  volume  = {108},
  number  = {2},
  pages   = {205--256},
  year    = {1978},
  doi     = {10.2307/1971166}
}

\end{document}